\documentclass[11pt,reqno]{amsart}

\usepackage[margin=1.2in]{geometry}
\usepackage[T1]{fontenc}
\usepackage{amssymb,mathtools}
\usepackage{microtype}
\usepackage{longtable,booktabs}

\usepackage{tikz}
\usetikzlibrary{patterns}
\usepackage{pgfplots}
\pgfplotsset{compat=1.18}
\usepackage{soul}

\usepackage{placeins}
\usepackage[numbers,sort&compress]{natbib}
\usepackage{hyperref}
\hypersetup{
    colorlinks=true,
    allcolors=blue!55!black,
    pdftitle={Balanced metric potentials at the large complex structure limit},
    pdfauthor={Per Berglund, Tristan Hubsch, Vishnu Jejjala, Viktor Mirjanic, Challenger Mishra}
    }
\newcommand{\PP}{\mathbb{P}}
\newcommand{\RR}{\mathbb{R}}
\newcommand{\ZZ}{\mathbb{Z}}
\newcommand{\QQ}{\mathbb{Q}}
\newcommand{\CC}{\mathbb{C}}
\newcommand{\Lag}{\mathbb{L}}
\DeclareMathOperator{\conv}{conv}
\DeclareMathOperator{\Vol}{Vol}
\DeclareMathOperator{\diag}{diag}
\DeclareMathOperator*{\argmax}{arg\,max}

\DeclarePairedDelimiter{\braces}{\lbrace}{\rbrace}
\DeclarePairedDelimiter{\bracks}{\lbrack}{\rbrack}
\DeclarePairedDelimiter{\parens}{\lparen}{\rparen}
\DeclarePairedDelimiter{\floor}{\lfloor}{\rfloor}
\DeclarePairedDelimiter{\abs}{\lvert}{\rvert}
\DeclarePairedDelimiter{\norm}{\lVert}{\rVert}

\usepackage{thmtools}
\declaretheorem[style=plain,name=Proposition,numberwithin=section]{proposition}
\declaretheorem[style=plain,name=Theorem,sharenumber=proposition]{theorem}
\declaretheorem[style=plain,name=Lemma,sharenumber=proposition]{lemma}
\declaretheorem[style=plain,name=Corollary,sharenumber=proposition]{corollary}
\declaretheorem[style=definition,name=Definition,sharenumber=proposition]{definition}
\declaretheorem[style=definition,name=Example,sharenumber=proposition]{example}
\declaretheorem[style=definition,name=Remark,sharenumber=proposition]{remark}
\declaretheorem[style=definition,name=Conjecture,sharenumber=proposition]{conjecture}
\declaretheorem[style=plain,name=Theorem]{maintheorem}

\newcommand\comment[1]{}

\numberwithin{equation}{section}

\title[Balanced metric potentials at the large complex structure limit]{Balanced metric potentials at the \\ large complex structure limit}

\author[P.~Berglund]{Per Berglund}
\address{Department of Physics and Astronomy, University of New Hampshire, Durham, NH 03824, USA}
\address{Theoretical Physics Department, CERN, 1211 Geneva, Switzerland}
\email{per.berglund@unh.edu}

\author[T.~H\"ubsch]{Tristan H\"ubsch}
\address{Department of Physics and Astronomy, Howard University, Washington, DC 20059, USA}
\email{thubsch@howard.edu}

\author[V.~Jejjala]{Vishnu Jejjala}
\address{Mandelstam Institute for Theoretical Physics, School of Physics, University of the Witwatersrand, Johannesburg, WITS 2050, South Africa}
\address{National Institute for Theoretical and Computational Sciences, Gauteng, South Africa}
\email{v.jejjala@wits.ac.za}

\author[V.~Mirjani\'c]{Viktor Mirjani\'c}
\address{Department of Computer Science and Technology, University of Cambridge, Cambridge CB3 0FD, UK}
\email{vvm22@cam.ac.uk}

\author[C.~Mishra]{Challenger Mishra}
\address{Department of Computer Science and Technology, University of Cambridge, Cambridge CB3 0FD, UK}
\email{cm2099@cam.ac.uk}


\begin{document}
\raggedbottom

\begin{abstract}
We show that semi-discrete optimal transport on the essential skeleton determines the logarithmic exponents of the diagonal entries of the balanced matrix for almost all Calabi\nobreakdash--Yau hypersurfaces in projective space at the large complex structure limit.
We consider the family $\prod_i z_i=\tau P(z)$ in $\mathbb{P}^{n-1}$, where $P$ is homogeneous of degree $n$ and its zero locus is transverse to every coordinate stratum.
At fixed monomial degree $k$, we prove that the monomial basis becomes asymptotically orthogonal as $\tau\to0$ and that the diagonal entries of the normalised balanced matrix satisfy $H_{\alpha\alpha}=|\tau|^{k f_\alpha+o(1)}$.
The weights $f_\alpha$ are uniquely determined by requiring that their minimum be zero and that the Laguerre cells indexed by the monomials have equal volume on the skeleton.
They are independent of $P$ and can be computed without solving the balanced equation on a smooth fibre.
For elliptic curves, this construction proves the conjectured formula for the exponents.
As $k\to\infty$, the weights converge uniformly to the Legendre dual of the semi-flat metric potential.
\end{abstract}

\maketitle
\section{Introduction}\label{sec:intro}

Calabi--Yau manifolds are the background geometries of string compactifications~\cite{Candelas:1985en}, and physical quantities such as normalised Yukawa couplings depend on their Ricci-flat K\"ahler metrics~\cite{berglund_precision_2025,Constantin:2024yxh,chervonyi_top_2026}. Yau's existence theorem~\cite{Yau:1978cfy} is not constructive, and these metrics are still primarily computed numerically~\cite{Headrick:2005ch,dklr,ashmore_machine_2020,Anderson:2020hux,Douglas:2020hpv,jejjala_neural_2022,Larfors:2021pbb,berglund_machine_2023}. Many numerical methods rest on balanced metrics~\cite{donaldson01,donaldson09}, which approximate target K\"ahler metrics by the Fubini--Study metrics of Hermitian forms on spaces of holomorphic sections.

Explicit descriptions are available in several settings. Near degenerate limits, there are convergent series near orbifold limits on a Kummer K3 surface~\cite{fu_explicit_2026} and a special Schoen threefold~\cite{fu_explicit_2026-1}, as well as physical constructions of K3 metrics from hyper-K\"ahler quotients and BPS data~\cite{kachru_k3_2020,kachru_k3_2020-1}. Away from such limits, a computer-assisted proof independent of Yau's theorem gives an explicit approximation with rigorous error bounds on the Fermat quartic~\cite{douglas_constructive_2026}.

The large complex structure limit is where mirror symmetry is best
understood~\cite{candelas_pair_1991,morrison,syz}. The expected collapse of
Ricci-flat metrics onto a real affine base is central to this picture, with
precise results in several cases~\cite{grosswilson,ksaffine,li}. Along
this degeneration the entries of the balanced forms spread over many scales
even at fixed degree. Numerical computations found power-law decay in the degeneration
parameter, with exponents depending on the monomial~\cite{berglund_balanced_2026}.
We prove that these exponents exist and identify them. In particular, we prove
the exponent formula conjectured for elliptic curves
in~\cite[\S4.2]{berglund_balanced_2026}.

Our result replaces the balanced equation at the large complex structure
limit by a semi-discrete optimal transport problem. The source is
the uniform probability measure on the skeleton $B$ and the target consists of
monomial sites on a dual simplex boundary $A$. Transport minimises a fixed cost while assigning the same mass to every site.
Figure~\ref{fig:lattice} shows the resulting cells for the quartic K3, whose skeleton
$B$ is the boundary of a tetrahedron. The full cells always have equal volume, although
they may not lie entirely on a single face.

In the dual formulation, weights attached to the sites move the cell
boundaries until the volumes agree. At fixed monomial degree, these weights give the logarithmic decay
exponents per unit degree of the balanced matrix. Distinct equal-volume
cells overlap only in sets of zero volume, which also controls asymptotic
orthogonality. Both the weights and the cells can be computed without solving
the balanced equation on a smooth fibre, and in particular without Monte Carlo integration.

We then let the degree grow. The weights approach a continuous transport potential on
the site boundary $A$. Figure~\ref{fig:potentials} shows
the weights on the monomial lattice and their approach to this limit. We further identify it with the dual of the
semi-flat potential via the tropical Monge--Amp\`ere problem of Hultgren, Jonsson,
Mazzon, and McCleerey~\cite{hjmm}.

\subsection{Calabi--Yau degenerations and balancing}

Let $n\ge3$, and consider the family of Calabi--Yau hypersurfaces
\begin{equation}\label{eq:dwork}
  X_\tau=\braces*{\prod_{i=1}^n z_i=\tau P(z)}
  \subset\PP^{n-1}
\end{equation}
of dimension $d=n-2$, where $P$ is an \emph{admissible} homogeneous polynomial of
degree $n$:

\begin{definition}[Admissibility]\label{def:admissible}
  A homogeneous polynomial $P$ of degree $n$ is \emph{admissible} if, for
  every coordinate projective subspace $Z$, the restriction $P|_Z$ is nonzero
  and its zero locus is smooth.
\end{definition}

This is the same condition as in~\cite[\S7]{hjmm}. It holds on a
nonempty Zariski-open set of polynomials, so it holds for generic $P$.
In particular, the Fermat polynomial $P=\sum_i z_i^n$ is admissible.

Admissibility ensures that the fibres $X_\tau$ are smooth for all
sufficiently small $\abs{\tau}>0$ and that the degeneration has
essential skeleton
\begin{equation}
  B=\partial\Delta^{n-1},\qquad
  \Delta^{n-1}=\{y\in\RR_{\ge0}^n:\textstyle\sum_i y_i=1\}.
\end{equation}
This is the dual complex of the degenerate fibre $\prod_i z_i=0$, with one
facet $\{y_i=0\}$ for each coordinate point, and it is the base of the
non-archimedean SYZ fibration of the family~\cite{nxy,mps}. We equip $B$ with the probability measure $\nu$ which has the same
constant integral affine density on every facet.

At a fixed degree $k\ge1$, the \emph{allowed} monomials, those not
divisible by $z_1\cdots z_n$, are indexed by the \emph{sites}
\begin{equation}
  A=\{\alpha\in\RR_{\ge0}^n:\textstyle\sum_i\alpha_i=1,\ \min_i\alpha_i=0\},
  \qquad \mathcal A_k=A\cap k^{-1}\ZZ^n.
\end{equation}
They form a basis
$s=(z^{k\alpha})_{\alpha\in\mathcal A_k}$ of
$H^0(X_\tau,\mathcal O(k))$ near the degeneration, and there are
$N=\abs{\mathcal A_k}$ of them. We balance against the Calabi--Yau volume
measure $\eta_\tau$, that is, $\abs{\Omega_\tau}^2$ normalised to a
probability measure. A positive
definite Hermitian $N\times N$ matrix $H$ is \emph{balanced} relative to
$\eta_\tau$~\cite[\S2.2]{donaldson09} if
\begin{equation}\label{eq:balanced}
  H^{-1}=N\int_{X_\tau}\frac{ss^\dagger}{s^\dagger Hs}\,d\eta_\tau .
\end{equation}
It exists and is unique up to a positive scalar (Section~\ref{sec:closing});
we fix the scalar by $\max_\alpha H_{\alpha\alpha}=1$. By~\eqref{eq:balanced},
$G=H^{-1}$ is the \emph{Gram matrix} of the monomials in the $L^2$ inner product
given by the Fubini--Study metric of $H$ and the measure $N\eta_\tau$. We
measure the degeneration by the logarithmic scale
\begin{equation}\label{eq:tdef}
  t=-\log\abs{\tau}.
\end{equation}
All limits $\tau\to0$ allow arbitrary nonzero complex parameters, with no
restriction on their arguments. For the Fermat polynomial $P(z) = \sum z_i^n$, the classical Dwork parameter is related by
$\tau=(n\psi)^{-1}$, so $t=\log\abs{n\psi}$.

\subsection{Main results}

Given weights $v=(v_\alpha)$, we assign to each site $\alpha$ the cell where
its cost $2\alpha\cdot y+v_\alpha$ is smallest:
\begin{equation}
  \Lag_\alpha^v
  =\{y\in B:2\alpha\cdot y+v_\alpha
  \le2\gamma\cdot y+v_\gamma\text{ for all }\gamma\in\mathcal A_k\}.
\end{equation}

\begin{figure}[htbp]
  \centering
  \input{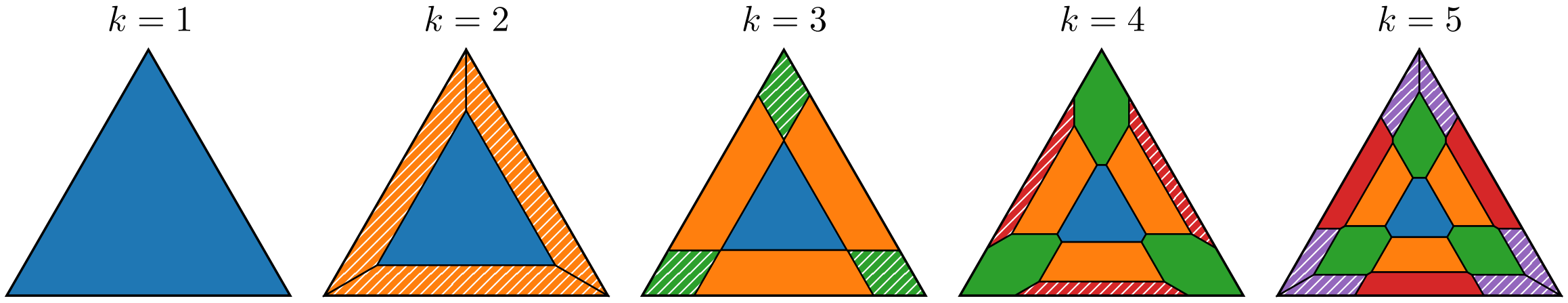}
  \caption{Primal transport solution. Equal-volume cells $\Lag^f_\alpha$ on the continuous
    K3 skeleton $B$. Each panel shows one
    face of the tetrahedron at monomial degree $k$. Full cells have
    equal volume while hatched pieces continue onto adjacent
    faces. Colours group symmetric cells.}
  \label{fig:lattice}
\end{figure}

\begin{figure}[htbp]
  \centering
  \usepgfplotslibrary{groupplots}
\begin{tikzpicture}
  \pgfmathsetlengthmacro{\weightPanelHeight}{0.173205081*\linewidth}
  \def\coarseMarkerSize{6pt}
  \def\mediumMarkerSize{4.5pt}
  \def\fineMarkerSize{2.9pt}
  \pgfmathsetmacro{\coarsePlotScale}{1-3*\coarseMarkerSize/\weightPanelHeight}
  \pgfmathsetmacro{\mediumPlotScale}{1-3*\mediumMarkerSize/\weightPanelHeight}
  \pgfmathsetmacro{\finePlotScale}{1-3*\fineMarkerSize/\weightPanelHeight}
  \begin{groupplot}[
      group style={group size=4 by 1, horizontal sep=0.03\linewidth},
      width=0.2\linewidth,
      height=\weightPanelHeight,
      scale only axis,
      axis equal image,
      hide axis,
      xmin=0, xmax=1, ymin=0, ymax=0.866025404,
      colormap/viridis,
      point meta min=0, point meta max=0.27,
      title style={font=\small},
    ]
    \nextgroupplot[title={$k=3$}, clip=false]
    \addplot[
      scatter, only marks, scatter src=explicit,
      mark=*, mark size=\coarseMarkerSize,
      mark options={draw opacity=0},
    ] table[
        x expr={0.5+\coarsePlotScale*(\thisrow{x}-0.5)},
        y expr={0.288675135+\coarsePlotScale*(\thisrow{y}-0.288675135)},
        meta=f,
      ] {tikz/weights_k3.dat};

    \nextgroupplot[title={$k=6$}, clip=false]
    \addplot[
      scatter, only marks, scatter src=explicit,
      mark=*, mark size=\mediumMarkerSize,
      mark options={draw opacity=0},
    ] table[
        x expr={0.5+\mediumPlotScale*(\thisrow{x}-0.5)},
        y expr={0.288675135+\mediumPlotScale*(\thisrow{y}-0.288675135)},
        meta=f,
      ] {tikz/weights_k6.dat};

    \nextgroupplot[title={$k=12$}, clip=false]
    \addplot[
      scatter, only marks, scatter src=explicit,
      mark=*, mark size=\fineMarkerSize,
      mark options={draw opacity=0},
    ] table[
        x expr={0.5+\finePlotScale*(\thisrow{x}-0.5)},
        y expr={0.288675135+\finePlotScale*(\thisrow{y}-0.288675135)},
        meta=f,
      ] {tikz/weights_k12.dat};

    \nextgroupplot[
      title={$k\to\infty$},
      colorbar,
      colorbar style={
          axis equal image=false,
          hide axis=false,
          xmin=0, xmax=1, ymin=0, ymax=0.27,
          width=0.25cm,
          height=\weightPanelHeight,
          title={$f$},
          ytick={0,0.05,0.10,0.15,0.20,0.25},
          ytick pos=right, tick align=outside, major tick length=2pt,
          tick style={black},
          tick label style={font=\scriptsize,
              /pgf/number format/fixed, /pgf/number format/precision=2},
        },
    ]
    \addplot graphics[xmin=0, xmax=1, ymin=0, ymax=0.866025404]
      {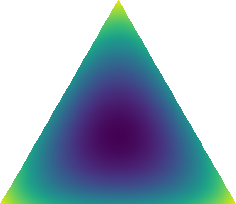};
    \addplot[black, line width=0.4pt]
    coordinates {(0,0) (1,0) (0.5,0.866025404) (0,0)};
  \end{groupplot}
\end{tikzpicture}
  \caption{Dual transport solution. Equal-volume weights $f_\alpha$ on the discrete
    K3 monomial sites $\mathcal A_k$.
    By Theorem~\ref{thm:main}, these weights determine the balanced matrix
    power laws at the large complex structure limit. Last panel approximates the limit with $k=3072$.}
  \label{fig:potentials}
\end{figure}
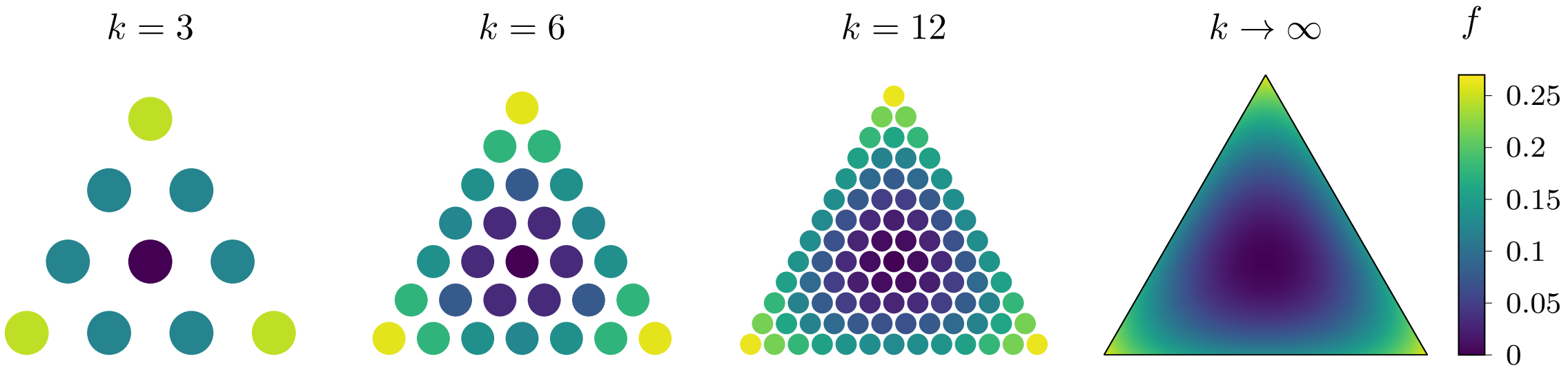

For a diagonal trial matrix $H=\diag(e^{-ktv_\alpha})$, balancing asks that
each monomial's share of $s^\dagger Hs$
integrates to
$1/N$. As $t\to\infty$,
these soft shares concentrate on the cells $\Lag_\alpha^v$, while the
logarithmic Calabi--Yau measure tends to $\nu$ on $B$. Equal monomial shares
therefore become equal cell volumes.
Figures~\ref{fig:lattice} and~\ref{fig:potentials} show the
equal-volume cells $\Lag^f_\alpha$ on $B$ and the corresponding weights $f_\alpha$ on $A$.

The factor $2$ in $2\alpha$ reflects $\abs{z^{k\alpha}}^2=e^{-2kt\alpha\cdot y}$ in the
logarithmic coordinates $y_i=-t^{-1}\log\abs{z_i}$, with the projective
representative chosen so that $\sum_iy_i=1$ (Section~\ref{sec:transport}).
Adding a common constant
to the weights leaves the cells unchanged. Both sites and weights are
normalised by the monomial degree, so that the transport cost has a fixed
scale as $k$ increases.

The balanced matrix $H$ itself is not diagonal, but the monomials become
asymptotically orthogonal (Theorem~\ref{thm:main}).

\begin{maintheorem}[Fixed-degree limit; Theorem~\ref{thm:unconditional}]\label{thm:main}
  Let $P$ be admissible and fix the degree $k\ge1$. Let $f$ be the
  unique weight vector with $\min f=0$ whose cells $\Lag_\alpha^f$ each
  have $\nu$-volume $1/N$, and normalise the balanced matrix by
  $\max_\alpha H_{\alpha\alpha}=1$. Then, as $\tau\to0$,
  \begin{equation}
    H_{\alpha\alpha}=\abs{\tau}^{kf_\alpha+o(1)},\qquad
    G_{\alpha\alpha}=\abs{\tau}^{-kf_\alpha+o(1)}
    \qquad(\alpha\in\mathcal A_k),
  \end{equation}
  and the correlation matrix
  $\mathcal C=\bigl(G_{\alpha\beta}/\sqrt{G_{\alpha\alpha}G_{\beta\beta}}\bigr)$
  tends to the identity: the monomials $z^{k\alpha}$ become asymptotically orthogonal.
  The weights $f$ depend only on $n$ and $k$, not on $P$.
\end{maintheorem}

By~\eqref{eq:Sninv} the weights are symmetric under permutations of the
coordinates, even when $P$ is not. They are largest at the pure powers
$z_i^k$ and vanish at the \emph{most balanced} sites. Those are the sites
for which, apart from one variable that does not occur, all variables of
$z^{k\alpha}$ appear to powers within one of each other
(Proposition~\ref{prop:balancing}). In the elliptic-curve case $n=3$, the
weights are
\begin{equation}\label{eq:floorlaw}
  f_\alpha=-ab+\frac1{k^2}\floor*{\frac{k^2}{4}}.
\end{equation}
Here $a+b=1$ and $\alpha=(a,b,0)$ up to permutation. For $n\ge4$, the weights are
already irrational at $k=2$. For the quartic K3, the pure squares $z_i^2$ have
exponent $2f_{e_i}=2/3-2\sqrt{10}/15\approx0.245$ (Example~\ref{ex:leveltwo}).
In Appendix~\ref{sec:examples} we prove~\eqref{eq:floorlaw}, give exact K3
values at small degrees, and document the numerical computations.

The second result gives the $k\to\infty$ limit of the lattice problem.
The sites become dense in $A$, and their weights approach a continuous
function $f^\infty$ on this fixed site boundary, as shown in Figure~\ref{fig:potentials}.

\begin{maintheorem}[Continuum limit; Theorem~\ref{thm:continuum} and Section~\ref{sec:tropMA}]\label{thm:contintro}
  The discrete weights $f^{(k)}$ on $\mathcal A_k$ uniformly converge to a continuous potential $f^\infty$ on $A$:
  \begin{equation}
    \max_{\alpha\in\mathcal A_k}
    \abs*{f^{(k)}_\alpha-f^\infty(\alpha)}\to0,\qquad (k\to\infty)
  \end{equation}
  and the limit $f^\infty$ is Legendre dual to the semi-flat metric potential on $B$.
\end{maintheorem}

\begin{figure}[htbp]
  \centering
  	\begin{tikzpicture}[
	>=latex, line cap=round,
	bx/.style={rounded corners=3pt, align=center, font=\small,
		inner sep=4pt, draw=black, fill=white,
		text width=29mm, minimum height=11mm},
	ar/.style={->, draw=black},
	lb/.style={font=\scriptsize, align=center, inner sep=1pt}
	]
	\def\xL{0} \def\xR{6} \def\yB{0} \def\yT{2.5}
	
	\node[bx] (BM) at (\xL,\yB) {balanced\\ potential on $X_\tau$};
	\node[bx] (RF) at (\xL,\yT) {Ricci-flat\\ potential on $X_\tau$};
	\node[bx, ultra thick] (LT) at (\xR,\yB) {equal-volume\\ problem on $B$};
	\node[bx] (SF) at (\xR,\yT) {semi-flat\\ potential on $B$};
	
	\draw[ar] (BM) -- (RF)
	node[lb, midway, left=2pt] {$k\to\infty$ at fixed $\tau$\\ \cite{donaldson09,keller09}};
	\draw[ar] (RF) -- (SF)
	node[lb, midway, above=1pt] {$\tau\to0$ collapse\\ \cite{li_canonical,hjmm}};
	\draw[ar,ultra thick] (BM) -- (LT)
	node[lb, midway, below=2pt] {$\tau\to0$ at fixed $k$\\
		Theorem~\ref{thm:main}};
	\draw[ar,ultra thick] (LT) -- (SF)
	node[lb, midway, right=2pt] {$k\to\infty$ continuum\\ Theorem~\ref{thm:contintro}};
\end{tikzpicture}
  \caption{The square of limiting problems, at the level of potentials, up to normalisation. This paper
    establishes the bottom-right route (bold). The left arrow is fixed-fibre
    approximation~\cite{keller09}, and the top arrow is the degeneration of the
    Ricci-flat potentials in the hybrid topology~\cite[Theorem~1.2]{li_canonical},
    with the skeleton potential identified by~\cite{hjmm}.}
  \label{fig:square}
\end{figure}
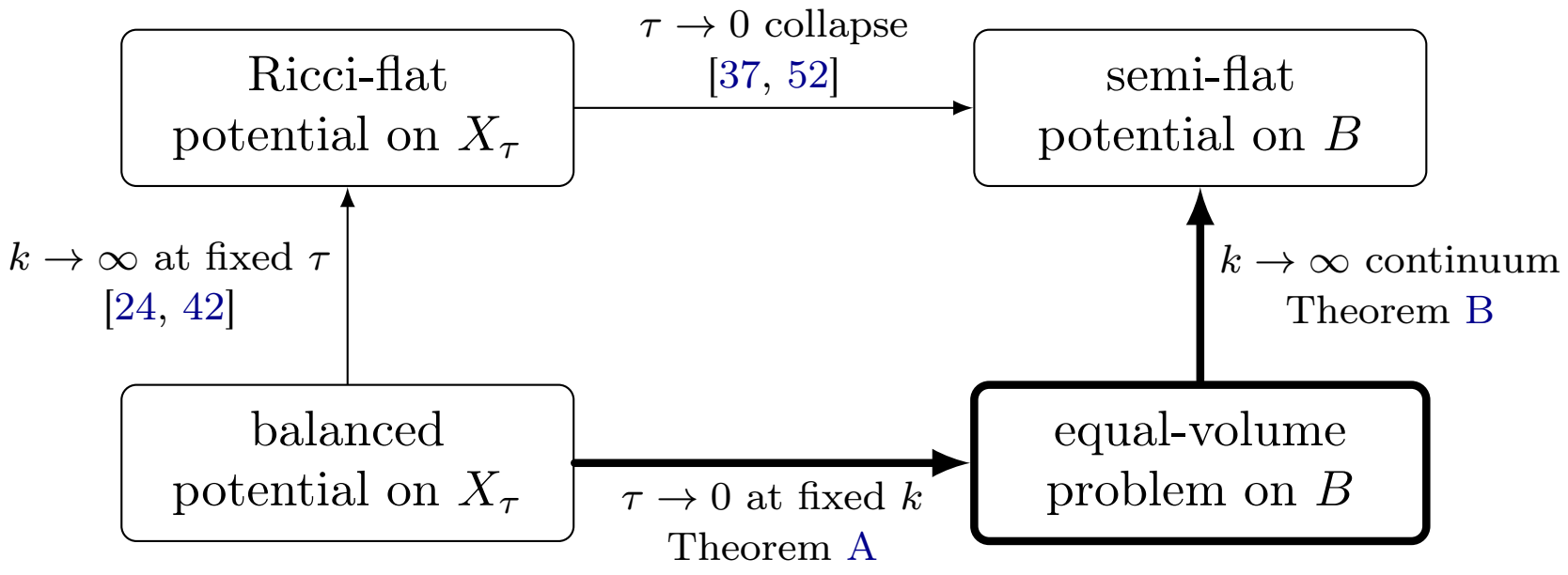

Theorems~\ref{thm:main} and~\ref{thm:contintro} combine at the level of
K\"ahler potentials (Corollaries~\ref{cor:potentials} and~\ref{cor:iterated}), as shown in Figure~\ref{fig:square}.
At fixed complex structure, the balanced
potentials converge to the Ricci-flat potential as
$k\to\infty$~\cite{keller09} (see also~\cite[Theorem~1.1]{ck}). As $\tau\to0$, Li proves hybrid
$C^0$ convergence of the rescaled Ricci-flat potentials to the
non-archimedean Calabi--Yau potential~\cite[Theorem~1.2]{li_canonical}.
For the families considered here, Hultgren--Jonsson--Mazzon--McCleerey
show its Hessian gives
the semi-flat model on its smooth affine locus~\cite[Theorem~A and \S9.1]{hjmm}. We
follow the other route around the square, first taking $\tau\to0$ at fixed $k$ and
then letting $k$ grow.

In Section~\ref{sec:equalvol} we solve the equal-volume problem: we show
that the transport dual has a symmetric maximiser, that the facet rule
makes the ties of symmetric weights null, and that cell volumes being at least
$1/N$ already determines the weights. In Section~\ref{sec:transport} we
establish the monomial basis and the weak convergence of the logarithmic
Calabi--Yau measures to $\nu$. Theorem~\ref{thm:main} is proved in
Section~\ref{sec:closing}. There the Gram diagonal gives soft-cell
weights, for which the balanced equation prescribes equal masses with
respect to a reweighted source. By Cauchy--Schwarz each contribution is at
most one and is exponentially small away from its cell. Once weak
convergence has turned these bounds into cell volumes of at least $1/N$
in the limit, comparison identifies the weights and null cell
intersections force the correlations to vanish. In
Section~\ref{sec:limit} we prove Theorem~\ref{thm:contintro} by
compactness of the cell couplings and identify the limit with the
solution of~\cite{hjmm}.

\subsection{Relation to other work}

Balanced metrics in the projective sense go back to Zhang, Luo, and
Donaldson~\cite{zhang,luo,donaldson01}, who relate them to Chow stability and
the constant scalar curvature equation. We use balancing against the fixed Calabi--Yau
measure, which is due to Bourguignon--Li--Yau and
Donaldson~\cite{bly,donaldson09}. Keller~\cite{keller09} shows
that at a fixed fibre these balanced metrics converge to the
Calabi--Yau metric as the degree grows; this is the left arrow of
Figure~\ref{fig:square}.

Berman relates Donaldson's iteration to
Sinkhorn's transport algorithm by
analogy~\cite[\S1.3.2]{berman_sinkhorn_2020}. For diagonal matrices,
equation~\eqref{eq:Jidentity} identifies the balancing functional with an
entropic transport dual at temperature $1/(kt)$.

Goto asks whether
rescaled balanced metrics on maximally degenerate Calabi--Yau families
have a non-archimedean balanced limit~\cite[Question~4.2.3]{goto}, and
proves this for totally degenerate abelian varieties, using Chow-type
balancing with Fang's criterion~\cite{fang} on the non-archimedean
side. For balancing against the Calabi--Yau measure, our limit
$-L^f\circ y$ is the tropical Fubini--Study potential per unit degree
of a norm diagonal in the monomial basis, with equal-volume weights on
the essential skeleton. Relating these limit norms to Fang's critical
metrics remains open.

The limiting skeleton and measure come from Boucksom--Jonsson~\cite{bj}
and the admissible hypersurface models of~\cite{hjmm}, building on the
weight functions and essential skeleta of~\cite{mn,nxy}. The skeleton is the
base of the non-archimedean SYZ fibration~\cite{nxy,mps}, an integral affine
manifold with singularities of the kind that appears in the programmes of
Strominger--Yau--Zaslow, Kontsevich--Soibelman, and
Gross--Siebert~\cite{syz,ks,grosssiebert}. Our result complements the collapse of
Ricci-flat metrics~\cite{grosswilson,li,li_metric} and the tropical
Monge--Amp\`ere theory of~\cite{hjmm,ah}.

Li's hybrid convergence theorem applies to polarised meromorphic
Calabi--Yau degenerations with positive-dimensional essential
skeleton~\cite[Theorem~1.2]{li_canonical}. Its proof includes local $L^2$
almost-orthogonality estimates~\cite[\S4.3]{li_canonical}. His subsequent work constructs
an optimal-transport description of the non-archimedean Monge--Amp\`ere
equation from valuatively independent section bases, using Okounkov bodies
to construct the target space, and proves the weak comparison
property~\cite[Theorems~4.2 and~4.5]{li_valuative_2026}. Blum--Liu supply
such bases, at sufficiently divisible degrees over the formal
disc~\cite[Theorem~1.3]{blum_valuative_2026}. For the Fermat family of
cubic curves, Hultgren and Khalid construct them explicitly; their
tropical theta functions differ from those of the monomial
basis~\cite{hultgren_khalid_2026}. Our result concerns the
fixed-degree balanced equation in the allowed monomial basis: we
identify the equal-volume weights and prove Gram orthogonality.

Transport
formulations of real Monge--Amp\`ere equations on compact Hessian
manifolds were developed by Hultgren--\"Onnheim~\cite{ho}.

The prescribed-volume variational problem has its classical antecedent
in Aurenhammer--Hoffmann--Aronov~\cite{aha}; compact-space duality and
stability are surveyed in~\cite{merigot_chapter_2021}. Derivatives of the
cell volumes and Newton methods are developed in~\cite{kmt} and, for singular
simplicial sources, in~\cite{merigot_meyron_thibert_2018}. The numerical
observations and ambient algorithms of~\cite{berglund_balanced_2026}
provide the motivation and comparison data in Appendix~\ref{sec:examples}.

\subsection{Notation and terminology}\label{sec:notation}

Unless stated otherwise, measures are normalised to probability measures.
For vectors, $\norm{\cdot}$ and $\abs{\cdot}$ denote Euclidean length;
for matrices, $\norm{\cdot}$ means $\norm{\cdot}_{\mathrm{op}}$.
The maximum norm of a real vector is $\norm v_\infty=\max_\alpha\abs{v_\alpha}$.
For scalar functions, $\norm{\cdot}_\infty$ is the supremum norm; in
particular, $\norm{g}_{C^0(A)}=\sup_{x\in A}\abs{g(x)}$.
We use $\norm{g}_{L^p(\nu)}=(\int_B\abs g^p\,d\nu)^{1/p}$ for
$1\le p<\infty$, with Euclidean length for vector-valued functions.

\begingroup
\renewcommand{\theHtable}{notation}
\begin{longtable}{@{}p{.1\textwidth}p{.85\textwidth}@{}}
  \toprule
  Symbol                      & Meaning                                                                                  \\
  \midrule
  \endfirsthead
  \toprule
  Symbol                      & Meaning (continued)                                                                      \\
  \midrule
  \endhead
  \bottomrule
  \endfoot
  $n,d$                       & Number of homogeneous coordinates, dimension $d=n-2$.                                    \\
  $k,N$                       & Monomial degree, number of allowed monomials.                                            \\
  $P$, $X_\tau$               & Admissible degree-$n$ polynomial
  $P$  defining the Calabi--Yau family $X_\tau$.                                                                         \\
  $\tau$, $t$                 & Complex degeneration parameter and its logarithmic scale $t=-\log\abs\tau$.              \\
  \midrule
  $V$                         & Hyperplane $\sum_i y_i=1$.                                                               \\
  $B$                         & Simplex boundary $B=\partial\Delta^{n-1}$.                                               \\
  $F_i$                       & Facet $F_i=\{y_i=0\}\cap B$.                                                             \\
  $A$                         & Polar dual of the skeleton $B$.                                                          \\
  $\mathcal A_k$              & Grid $A\cap k^{-1}\ZZ^n$ indexing the allowed monomials.                                 \\
  $s$                         & Allowed monomial basis
  $s=(z^{k\alpha})_{\alpha\in\mathcal A_k}$.                                                                             \\
  \midrule
  $\mu_k$, $\mu$              & Uniform measure on the sites $\mathcal A_k$, and its weak limit on $A$.                  \\
  $\nu$                       & Uniform measure on $B$.                                                                  \\
  $\eta_\tau$, $\lambda_\tau$ & Calabi--Yau measure on $X_\tau$ and its logarithmic pushforward
  $\lambda_\tau=(y_\tau)_*\eta_\tau$ on $V$.                                                                             \\
  $v$, $f$                    & General cell weights and equal-volume weights, with $\min f=0$.                          \\
  $c_\alpha^v$                & Transport cost $c_\alpha^v(y)=2\alpha\cdot y+v_\alpha$.                                  \\
  $L^v$, $h_\alpha^v$         & Lower envelope $L^v=\min_\gamma c_\gamma^v$, and the margin $h_\alpha^v=c_\alpha^v-L^v$. \\
  $\Lag_\alpha^v$             & Laguerre cell $\{h_\alpha^v=0\}\cap B$;
  the equal-volume cells have $\nu(\Lag_\alpha^f)=1/N$.                                                                  \\
  \midrule
  $H$, $G$                    & Balanced matrix, Gram matrix $G=H^{-1}$.                                                 \\
  $\mathcal C$                & Gram correlation matrix
  $\mathcal C_{\alpha\beta}=G_{\alpha\beta}/\sqrt{G_{\alpha\alpha}G_{\beta\beta}}$.                                      \\
  $\theta_\alpha$             & Gram weights
  $\theta_\alpha=(kt)^{-1}\log G_{\alpha\alpha}$ at finite $t$.                                                          \\
  $u_\alpha^v$                & Soft assignment
  $u_\alpha^v=e^{-ktc_\alpha^v}/\sum_\gamma e^{-ktc_\gamma^v}$.                                                          \\
\end{longtable}
\addtocounter{table}{-1}
\endgroup

\section{Equal-volume cells on the simplex boundary }\label{sec:equalvol}

Throughout this section we fix integers $n\ge3$ and $k\ge1$. The standard simplex
$\Delta^{n-1}=\{y\in\RR^n_{\ge0}:\sum_iy_i=1\}$ spans the hyperplane
$V=\{y\in\RR^n:\sum_iy_i=1\}$, and $B=\partial\Delta^{n-1}$ is its boundary
in $V$. The monomials will be labelled by points of another simplex
boundary $A$, the boundary of the simplex of normalised monomial
exponents. Its coordinates have the same description as $B$, but sites in
$A$ describe monomial slopes rather than logarithmic positions. In Section~\ref{sec:tropMA} we
identify these two boundaries with a pair of polar simplices through the
dictionary~\eqref{eq:dict}. The
\emph{allowed sites} are
\begin{equation}\label{eq:sites}
  \mathcal A_k=A\cap k^{-1}\ZZ^n
  =\{\alpha\in k^{-1}\ZZ_{\ge0}^n:\textstyle\sum_i\alpha_i=1,\ \min_i\alpha_i=0\}.
\end{equation}
The site $\alpha$ indexes the degree-$k$ monomial $z^{k\alpha}$. Their number is
\begin{equation}\label{eq:Ncount}
  N=\dim H^0\parens*{\PP^{n-1}, \mathcal O(k)} -  \dim H^0\parens*{\PP^{n-1}, \mathcal O(k-n)}
  = \binom{k+n-1}{n-1}-\binom{k-1}{n-1},
\end{equation}
where the second term is zero for $k<n$. Indeed, integer exponent vectors of degree $k$ with strictly positive coordinates can be identified with degree-$(k-n)$ lattice points with non-negative coordinates by subtracting $\mathbf1$.

The facets of $B$ are the sets $F_i=\{y\in B:y_i=0\}$ on which one
coordinate vanishes, and each has dimension $d=n-2$. We give each facet
its integral affine measure, the Lebesgue measure normalised by the integer
lattice, and normalise their sum to a probability measure $\nu$, so that
$\nu(E)$ is the \emph{volume} of $E$. By
symmetry $\nu(F_i)=1/n$. The measure $\nu$ has full support on $B$, and a
facet meets every affine hyperplane not containing it in a $\nu$-null set;
in particular, distinct facets meet in a $\nu$-null set.

Throughout, the indices $i,j,\ell$ label coordinates; the letter $k$ is reserved for the degree. Sites are denoted $\alpha,\beta$,
while $\gamma$ runs over all sites in minima, sums, and quantifiers. A weight
vector is $v$ in general and $f$ for the equal-volume solution below; objects
built from a weight vector carry it as a superscript.

For $v\in\RR^{\mathcal A_k}$, define on $V$ the costs and their lower
envelope by
\begin{equation}\label{eq:envelope}
  c_\alpha^v(y)=2\alpha\cdot y+v_\alpha,
  \qquad
  L^v(y)=\min_{\gamma\in\mathcal A_k}c_\gamma^v(y).
\end{equation}
Their closed Laguerre cells on $B$ are the zero sets of the \emph{margins}
$h_\alpha^v$:
\begin{equation}\label{eq:cell}
  \Lag_\alpha^v=\{y\in B:h_\alpha^v(y)=0\},
  \qquad
  h_\alpha^v=c_\alpha^v-L^v\ge0 .
\end{equation}
The cells cover $B$ and depend on $v$ only modulo addition of a constant.
We seek weights $f$ satisfying
\begin{equation}\label{eq:equalvol}
  \nu(\Lag_\alpha^f)=\frac1N
  \qquad(\alpha\in\mathcal A_k).
\end{equation}
For an unnormalised measure the prescribed volume is $\nu(B)/N$, so rescaling
$\nu$ does not change the weights. The measures used later in
Section~\ref{sec:limit} and Appendix~\ref{app:floorlaw} therefore give the
same problem.

For arbitrary weights $v$, distinct costs can agree on a whole facet, so
closed cells can overlap in positive measure. For example, on the quartic
K3 ($n=4$, $k=3$) the sites $e_1$ and $\beta=(e_2+e_3+e_4)/3$ of $z_1^3$
and $z_2z_3z_4$ have the same cost on $F_1$ whenever $v_{e_1}=v_\beta+2/3$.

We first show that for symmetric weights distinct cells meet only in null
sets. Then we construct a symmetric equal-volume
partition, and conclude that even the weaker inequalities $\nu(\Lag_\alpha^v)\ge1/N$
determine weights $v$ modulo constants.

\subsection{Symmetric weights and the facet rule}

A permutation $\sigma\in S_n$ acts on the sites $\mathcal A_k$ and on $B$
by permuting the coordinates. This action preserves their uniform measures
$\mu_k$ and $\nu$. It acts on weights by $(\sigma v)_{\sigma\alpha}=v_\alpha$,
and the envelopes~\eqref{eq:envelope} then satisfy
$L^{\sigma v}(\sigma y)=L^v(y)$. We call $v$ \emph{symmetric} if
$\sigma v=v$ for every $\sigma$, in which case $L^v(\sigma y)=L^v(y)$. For such $v$ the exchange of two
coordinates of a site $\alpha$ preserves the weight but changes the overall cost $c$, which restricts the shape of $\Lag_\alpha^v$.

\begin{lemma}[Facet rule]\label{lem:rearrange}
  Suppose $v$ is symmetric.
  \begin{enumerate}
    \item[(i)] If $y\in\Lag_\alpha^v$, then $y$ and $\alpha$ are oppositely
          ordered. For all $i,j$,
          \begin{equation}\label{eq:rearrange}
            (\alpha_i-\alpha_j)(y_i-y_j)\le0.
          \end{equation}
    \item[(ii)] Every point of $\Lag_\alpha^v$ lies on some facet $F_i$ with
          $\alpha_i=\max_j\alpha_j$. In particular, if $y\in\Lag_\alpha^v$
          lies in the relative interior of $F_i$, then $\alpha_i=\max_j\alpha_j>0$.
    \item[(iii)] Distinct cells of $v$ meet in $\nu$-null sets.
  \end{enumerate}
\end{lemma}

\begin{proof}
  For (i), let $\sigma$ be the transposition of $i$ and $j$. By symmetry
  $v_{\sigma\alpha}=v_\alpha$, so minimality at $y$ gives
  \begin{equation}
    0\le c_{\sigma\alpha}^v(y)-c_\alpha^v(y)
    =-2(\alpha_i-\alpha_j)(y_i-y_j).
  \end{equation}

  For (ii), let $y\in\Lag_\alpha^v$ and choose $i$ such that $\alpha_i$ is the largest.
  If $y_i=0$ we are done, so we may assume $y_i>0$. Since $y\in B$, some
  coordinate $y_j$ vanishes, and then $y_i>y_j$, so (i) gives
  $\alpha_i\le\alpha_j$. Thus $\alpha_j$ is maximal as well, and
  $y\in F_j$. For the last claim, a relative interior point of $F_i$ lies on
  no other facet, so the facet found above is $F_i$, and $\alpha_i$ is
  maximal, hence positive.

  For (iii), let $\alpha\ne\beta$ and suppose their cells meet in positive
  measure. Some facet $F_i$ carries a positive-measure part of the
  intersection. The relative boundary of $F_i$ is null, so the two cells
  share relative interior points of that facet. The affine function
  $c_\alpha^v-c_\beta^v$ then vanishes on a positive-measure subset of $F_i$,
  hence on its affine span.

  The vectors $e_j-e_\ell$ with $j,\ell\ne i$ are tangent to $F_i$, and
  differentiating $c_\alpha^v-c_\beta^v$ along them gives
  $\alpha_j-\beta_j=\alpha_\ell-\beta_\ell$. Thus $\alpha_j-\beta_j=x$
  for all $j\ne i$, with $x$ independent of $j$.

  Since both cells contain relative interior points of $F_i$, (ii)
  gives $\alpha_i,\beta_i>0$. Each site is allowed, so it has a zero
  among its other coordinates. Therefore
  $0=\min_{j\ne i}\alpha_j=\min_{j\ne i}\beta_j+x=x$. Then
  $\alpha_j=\beta_j$ for $j\ne i$, and $\alpha_i=\beta_i$ because both
  sites have coordinate sum one, so $\alpha=\beta$, a contradiction.
\end{proof}

In the example above, symmetry of $v$ prevents $e_1$ and $\beta$ from
sharing a region of $F_1$ even when their costs agree there. By
Lemma~\ref{lem:rearrange}(ii) the cell of $\beta$ misses the relative
interior of $F_1$: there, sites such as $(e_1+e_2+e_3)/3$ have lower
cost. So if $v_{e_1}=v_\beta+2/3$, the cell of $e_1$, which lies in
$F_1$, is $\nu$-null.

\subsection{Existence and uniqueness of the weights}

We find the weights by maximising the concave dual functional
\begin{equation}\label{eq:dual}
  \mathcal E(v)=\int_B L^v\,d\nu-\frac1N\sum_{\gamma\in\mathcal A_k}v_\gamma.
\end{equation}
This is the semi-discrete transport dual~\cite{aha,merigot_chapter_2021} for cost $2\alpha\cdot y$, source
$\nu$, and target assigning equal mass $1/N$ to each site in $\mathcal A_k$. To relate its
maximisers to~\eqref{eq:equalvol}, we lower one weight $v_\alpha$. With
$e_\alpha$ the standard basis vector of $\RR^{\mathcal A_k}$ at $\alpha$,
the one-sided derivative is
\begin{equation}\label{eq:dualonesided}
  \left.\frac{d}{d\epsilon}\right|_{\epsilon=0^+}\mathcal E(v-\epsilon e_\alpha)
  =\frac1N-\nu(\Lag_\alpha^v).
\end{equation}
Indeed, the right derivative of $L^{v-\epsilon e_\alpha}(y)$ is $-1$ exactly when
$\alpha$ attains the minimum, including ties, and is zero otherwise. The
difference quotients are bounded by one, so dominated convergence lets us
exchange the derivative and the integral over $B$, which gives the volume.
At a maximiser, every closed cell therefore has volume at least
$1/N$. If the ties are null, the cell volumes sum to one, so they all equal $1/N$.

\begin{proposition}[Existence]\label{prop:exist}
  The functional $\mathcal E$ has a symmetric maximiser, and every symmetric
  maximiser solves~\eqref{eq:equalvol}.
\end{proposition}

\begin{proof}
  The functional is continuous and invariant under adding a constant,
  so we may restrict it to the slice $\min v=0$. There we can choose
  $\beta$ with $v_\beta=0$.
  Since $0\le\beta\cdot y\le1$ on $B$,
  \begin{equation}
    \mathcal E(v)\le2-\frac{\max v}{N}.
  \end{equation}
  The set $\braces{v\in\RR^{\mathcal A_k}\colon \min v=0,\ \mathcal E(v) \ge \mathcal E(0)}$ is non-empty, closed, and bounded, so it is compact and a maximiser exists.
  Coordinate permutations preserve $\mathcal E$, so every $\sigma v$ is again
  a maximiser, and by concavity so is the average of the $\sigma v$ over
  $S_n$, which is symmetric. A symmetric maximiser has null ties by Lemma~\ref{lem:rearrange}(iii), so
  the preceding argument gives~\eqref{eq:equalvol}.
\end{proof}

Once one solution is available, the lower bounds alone determine the weights,
symmetric or not.

\begin{proposition}[Comparison]\label{prop:comparison}
  Let $f$ solve~\eqref{eq:equalvol}, and let $v\in\RR^{\mathcal A_k}$ satisfy
  $\nu(\Lag_\alpha^v)\ge1/N$ for every $\alpha$. Then $v-f$ is constant.
\end{proposition}

\begin{proof}
  Put $M=\max_\alpha(v_\alpha-f_\alpha)$, and let $\mathcal S\subseteq\mathcal A_k$
  be the set of sites attaining it. We want to show that $\mathcal S=\mathcal A_k$.
  For $\alpha\in\mathcal S$ and
  $y\in\Lag_\alpha^v$, every site $\gamma$ satisfies
  \begin{equation}
    c_\alpha^f(y)+M=c_\alpha^v(y)\le c_\gamma^v(y)
    =c_\gamma^f(y)+(v_\gamma-f_\gamma)\le c_\gamma^f(y)+M.
  \end{equation}
  Thus $\alpha$ also minimises the $f$-costs at $y$, so
  $\Lag_\alpha^v\subseteq\Lag_\alpha^f$. Since we have $\nu(\Lag_\alpha^v) \ge 1/N = \nu(\Lag_\alpha^f)$, the two
  must be equal up to a null set, meaning $\nu(\Lag_\alpha^f \setminus \Lag_\alpha^v) = 0$.

  Suppose $\mathcal S\ne\mathcal A_k$, and write
  \begin{equation}
    U = \bigcup_{\alpha\in\mathcal S} \Lag_\alpha^v, \qquad
    W = \bigcup_{\beta\notin\mathcal S} \Lag_\beta^f.
  \end{equation}
  Both are finite unions of closed cells so they are closed relative to $B$. They are
  nonempty because both index sets are nonempty and every cell in the unions has volume at least $1/N$.

  The $f$-cells cover $B$, and $B\setminus(U\cup W) \subseteq \bigcup_{\alpha\in\mathcal S}\parens{\Lag_\alpha^f\setminus\Lag_\alpha^v}$. Each set on the right is null by the preceding volume comparison, so $U\cup W$ covers $B$ up to a null set. Furthermore, $B\setminus\parens*{U\cup W}$ is open since its complement is closed. Since $\nu$ has full support on $B$, every $\nu$-null open set is empty, so $U\cup W=B$.

  Let $y\in\Lag_\beta^f$ with $\beta\notin\mathcal S$. Then $v_\beta - f_\beta < M$, so
  \begin{equation}
    c_\beta^v(y)=c_\beta^f(y) + v_\beta - f_\beta < c_\beta^f(y) + M
    \le c_\alpha^f(y) + M = c_\alpha^v(y).
  \end{equation}
  Therefore, $\beta$ has lower $v$-cost than every $\alpha\in\mathcal S$, so $y\notin\Lag_\alpha^v$, and $U\cap W=\varnothing$. This contradicts connectedness of $B$: two disjoint nonempty closed sets cannot cover it. Hence $\mathcal S = \mathcal A_k$.
\end{proof}

Uniqueness of optimal dual potentials also follows from the connected-support
criterion of~\cite[Example~3]{staudt_uniqueness_2025}. The stronger comparison
above does not assume that $v$ is optimal: it uses only closedness of $\Lag$,
connectedness of $B$, and full support of $\nu$. The same proof works
for arbitrary positive target masses summing to one.

\begin{theorem}[Equal-volume weights]\label{thm:equalvol}
  Problem~\eqref{eq:equalvol} has a solution, unique modulo constants, whose
  cells meet in null sets. The maximisers of $\mathcal E$ are exactly the
  solutions.
\end{theorem}

\begin{proof}
  By Proposition~\ref{prop:exist} there is a symmetric maximiser $f$
  that solves~\eqref{eq:equalvol}. Every solution, and by~\eqref{eq:dualonesided} every
  maximiser, has all cell volumes at least $1/N$, so by
  Proposition~\ref{prop:comparison} it differs from $f$ by a constant. This
  constant changes neither $\mathcal E$ nor the cells, so the solutions and
  the maximisers are exactly this family. Since volumes are $1/N$,
  distinct cells meet in null sets.
\end{proof}

From now on we normalise the solution by $\min f=0$. Permuting coordinates
carries a solution to a solution, so uniqueness in this normalisation gives
\begin{equation}\label{eq:Sninv}
  f_{\sigma\alpha}=f_\alpha\qquad(\sigma\in S_n),
\end{equation}
and Lemma~\ref{lem:rearrange} applies to $f$. This symmetry comes from
$\nu$ alone: neither the polynomial $P$ nor the weights $v$ in
Proposition~\ref{prop:comparison} need to be symmetric.

\begin{lemma}[Facet pieces]\label{lem:facetpieces}
  For each site $\alpha$, let $I = \argmax \alpha$ be the set of indices $i$
  for which $\alpha_i$ is maximal. The cell $\Lag_\alpha^f$ lies in the union
  of the facets $F_i$ with $i\in I$. On each of these facets it is a convex
  polytope of dimension $d$, with volume
  \begin{equation}\label{eq:facetmass}
    \nu(\Lag_\alpha^f\cap F_i)=\frac{1}{N\abs{I}}\qquad(i\in I).
  \end{equation}
\end{lemma}

\begin{proof}
  The first claim is the facet rule. Permutations fixing $\alpha$ exchange
  the facets $F_i$ with $i\in I$, and by~\eqref{eq:Sninv} they preserve
  both $\nu$ and the cell, so the pieces on these facets have equal
  volumes. Distinct facets meet in null sets, so these volumes sum to
  $1/N$. Each piece is cut out of the simplex $F_i$ by the affine
  inequalities $c_\alpha^f\le c_\gamma^f$, and it has positive volume, so it
  has dimension $d$.
\end{proof}

\subsection{Convexity and extremal weights}

Since the cells have equal volumes, $f$ is strictly convex along segments
of sites (Lemma~\ref{lem:convexity}). From this we locate its zeros and its
maxima (Proposition~\ref{prop:balancing}).

\begin{lemma}[Convexity]\label{lem:convexity}
  Let $\alpha,\beta$ be distinct sites, and $0<\rho<1$ such that
  $\gamma=(1-\rho)\alpha+\rho\beta$ is also a site. Then
  $f_\gamma<(1-\rho)f_\alpha+\rho f_\beta$.
\end{lemma}

\begin{proof}
  By Lemma~\ref{lem:facetpieces}, $\Lag_\gamma^f\cap F_i$ is a convex
  polytope of dimension $d$ for some $i$; let $y$ be a relative
  interior point. There $\gamma$ strictly beats every other site: if
  another cost also attained the minimum at $y$, its difference with
  $c_\gamma^f$ would be an affine function, nonnegative on that
  polytope and zero at an interior point, hence zero on it, and the two
  cells would share positive volume, contrary to
  Theorem~\ref{thm:equalvol}. Therefore
  $c_\gamma^f(y)<(1-\rho)c_\alpha^f(y)+\rho c_\beta^f(y)$, and since
  $\gamma\cdot y=(1-\rho)\alpha\cdot y+\rho\beta\cdot y$ this is the
  asserted inequality.
\end{proof}

The weights will vanish exactly at the sites whose entries are as equal as
possible. We call a site \emph{most balanced} if deleting one of its zero
entries leaves entries within $1/k$ of each other. The most balanced sites form a single orbit:
the $n-1$ remaining entries are $q/k$ and $(q+1)/k$, where
$q=\floor{k/(n-1)}$, with the latter occurring $k-(n-1)q$ times. The pure-power
sites $e_i$ form a single orbit too.

\begin{proposition}[Balancing]\label{prop:balancing}
  Let $\alpha\in\mathcal A_k$ and indices $i,j$ satisfy $\alpha_i\ge\alpha_j+2/k$,
  and suppose that $\beta=\alpha-(e_i-e_j)/k$ is allowed. Then $f_\beta<f_\alpha$.
  Consequently $f$ vanishes exactly at the most balanced sites, and it is
  maximal exactly at the pure powers.
\end{proposition}

\begin{proof}
  With $m=k(\alpha_i-\alpha_j)\ge2$ and $\sigma_{ij}$ the transposition of $i$
  and $j$, we can write $\beta=(1-\tfrac1m)\alpha+\tfrac1m\sigma_{ij}\alpha$,
  which is neither $\alpha$ nor $\sigma_{ij}\alpha$. Since
  $f_{\sigma_{ij}\alpha}=f_\alpha$, Lemma~\ref{lem:convexity} gives
  $f_\beta<f_\alpha$.

  For the consequences, fix a zero of a site $\alpha$ and move increments of $1/k$
  only between the other coordinates, so that every site on the way stays
  allowed. If $\alpha$ is not most balanced, two of these entries differ by at
  least $2/k$, and moving $1/k$ from the larger to the smaller lowers $f$. If
  $\alpha$ is not a pure power, moving $1/k$ from another positive entry to a
  largest entry raises $f$. Both extreme
  classes are single orbits, and $\min f=0$.
\end{proof}

\begin{example}[Degree two]\label{ex:leveltwo}
  Let $k=2$. The sites are the pure-power sites $e_i$ and the mixed sites
  $(e_i+e_j)/2$, so $N=n(n+1)/2$. The mixed sites are the most balanced ones, so
  Proposition~\ref{prop:balancing} gives $f_{(e_i+e_j)/2}=0<f_{e_i}$. By
  Lemma~\ref{lem:rearrange}(ii), $\Lag^f_{e_i}\subset F_i$ and
  $\Lag^f_{(e_i+e_j)/2}\subset F_i\cup F_j$. On $F_i$ the costs of $e_i$ and of
  the sites $(e_i+e_j)/2$ with $j\ne i$ are
  \begin{equation}
    c^f_{e_i}=f_{e_i},
    \qquad
    c^f_{(e_i+e_j)/2}=y_j.
  \end{equation}
  Other cells miss the relative interior of $F_i$ by Lemma~\ref{lem:rearrange}. Specifically, for distinct $j,\ell\ne i$, their costs are larger:
  $c^f_{e_\ell}=2y_\ell+f_{e_i}$ and
  $c^f_{(e_j+e_\ell)/2}=y_j+y_\ell$.
  Therefore
  $\Lag^f_{e_i}=\{y\in F_i:y_j\ge f_{e_i}\text{ for all }j\ne i\}$.
  Positive cell volume gives $r=1-(n-1)f_{e_i}>0$. The cell is a copy of
  $F_i$ scaled by $r$, so $\nu(\Lag^f_{e_i})=r^d/n$.
  Since $f$ solves~\eqref{eq:equalvol}, this volume is $1/N$, that is,
  $r^d=2/(n+1)$, and we obtain
  \begin{equation}\label{eq:levelk2gen}
    f_{e_i}=\frac{1}{n-1}\parens*{1-\parens*{\frac{2}{n+1}}^{1/(n-2)}},
    \qquad
    f_{(e_i+e_j)/2}=0.
  \end{equation}
  For the quartic K3 this gives $f_{e_i}=1/3-\sqrt{10}/15\approx0.123$, and the corresponding exponent $2f_{e_i}\approx0.245$. The second panel of Figure~\ref{fig:lattice} shows the cells.
\end{example}

\section{The degeneration and its limiting measure}\label{sec:transport}

We now relate the simplex boundary to the family~\eqref{eq:dwork} and
prove the two facts that Section~\ref{sec:closing} needs: (i)~the monomials
$z^{k\alpha}$ form a basis near the degeneration (Lemma~\ref{lem:basis}),
and
(ii)~the logarithmic Calabi--Yau measures converge weakly to $\nu$
(Proposition~\ref{prop:measure}). Throughout this section $P$ is admissible
(Definition~\ref{def:admissible}), and $\tau$ ranges over a small complex disc
$\mathbb D$ punctured at zero, with $t=-\log\abs\tau$ as in~\eqref{eq:tdef}.

\subsection{Smooth fibres and a monomial basis}\label{sec:basis}

Since $P$ is admissible, the generic fibre is smooth~\cite[\S7]{hjmm}, so
for a sufficiently small $\mathbb D$, every $X_\tau$ with $\tau\ne0$ is
smooth.
The monomial basis on the special fibre persists by finite-dimensional
linear algebra.

\begin{lemma}[Monomial basis]\label{lem:basis}
  At fixed $k$, for all sufficiently small $\abs\tau$, the monomials
  $z^{k\alpha}$, $\alpha\in\mathcal A_k$, form a basis of
  $H^0(X_\tau,\mathcal O(k))$.
\end{lemma}

\begin{proof}
  Let $\CC[z]_j=H^0(\PP^{n-1},\mathcal O(j))$ denote homogeneous polynomials of degree $j$, with
  $\CC[z]_j=0$ for $j<0$, and let $U_k$ be the span of the allowed
  monomials. Consider the square linear map
  \begin{equation}
    U_k\oplus \CC[z]_{k-n}\longrightarrow \CC[z]_k,
    \qquad (u,q)\longmapsto u+\bigl(\textstyle\prod_i z_i-\tau P\bigr)q.
  \end{equation}
  At $\tau=0$ we have
  \begin{equation}
    \CC[z]_k=U_k\oplus\bigl(\textstyle\prod_i z_i\bigr)\CC[z]_{k-n},
  \end{equation}
  so the map is invertible at zero. Its matrix depends polynomially on $\tau$, so it
  remains invertible for sufficiently small $\abs\tau$. Since $n\ge3$, we have the
  hypersurface exact sequence
  \begin{equation}
    0\longrightarrow \CC[z]_{k-n}
    \xrightarrow{\cdot(\prod_i z_i-\tau P)}\CC[z]_k
    \longrightarrow H^0(X_\tau,\mathcal O(k))\longrightarrow
    H^1(\PP^{n-1},\mathcal O(k-n))=0.
  \end{equation}
  This invertibility therefore identifies $U_k$ with
  $H^0(X_\tau,\mathcal O(k))$.
\end{proof}

The explicit reduction of the remaining monomials is used only when
comparing numerical matrices, in Appendix~\ref{sec:validation}.

\subsection{Logarithmic coordinates}

On the projective torus, we normalise $\Omega_\tau$ as the residue of
$\omega/(1-\tau P/\prod_i z_i)$, where $\omega$ is the invariant
logarithmic volume form, and write
\begin{equation}
  \Vol_\tau=\int_{X_\tau}\abs{\Omega_\tau}^2,\qquad
  \eta_\tau=\frac{\abs{\Omega_\tau}^2}{\Vol_\tau}.
\end{equation}
Only the probability measure $\eta_\tau$ enters the balanced equation. The
coordinate divisors are $\eta_\tau$-null: $X_\tau\cap\{z_i=0\}=\{z_i=P=0\}$ is
a proper subvariety of $X_\tau$, since $P$ does not vanish identically on
$\{z_i=0\}$. On their complement,
we can choose a projective representative such that
\begin{equation}\label{eq:logcoords}
  \sum_i\log\abs{z_i}=-t,\qquad
  y_i=-\frac1t\log\abs{z_i}.
\end{equation}
Then $y\in V$, and
\begin{equation}\label{eq:monomialcost}
  \abs{z^{k\alpha}}^2=e^{-2kt\alpha\cdot y}.
\end{equation}
This defines a map $y_\tau$, or simply $y$, from the complement of the
coordinate divisors to $V$. It pushes $\eta_\tau$ forward to the measure
\begin{equation}
  \lambda_\tau=(y_\tau)_*\eta_\tau.
\end{equation}
The finite-fibre measure $\lambda_\tau$ lives on $V$, while its limit below is
supported on $B$. Integrals involving phases are taken on $X_\tau$ against
$\eta_\tau$, while integrals of functions of $y$ may be taken against
$\lambda_\tau$. We write $\lambda_\tau\rightharpoonup\nu$ if
$\int_Vg\,d\lambda_\tau\to\int_Bg\,d\nu$ for every bounded continuous function
$g$ on $V$. By the portmanteau theorem~\cite[Theorem~2.1]{billingsley}, this
implies $\limsup\lambda_\tau(K)\le\nu(K)$ for every closed set $K\subset V$.

\subsection{The measure on the skeleton}\label{sec:measure}

The degeneration
\begin{equation}
  \mathcal X=\{\textstyle\prod_i z_i-\tau P(z)=0\}\longrightarrow\mathbb D
\end{equation}
has special fibre $\prod_iz_i=0$, the union of the coordinate hyperplanes.
Its essential skeleton~\cite{mn,nxy} is $B$, with the facet $F_i=\{y_i=0\}$
dual to the coordinate point $\zeta_i=\{z_j=0:j\ne i\}$~\cite[\S7.2]{hjmm}.
The measure limit follows from the degeneration theorem
of Boucksom--Jonsson~\cite[Theorem~8.1]{bj}. We check its coordinates and
residual weights for the concrete logarithmic map~\eqref{eq:logcoords}.

\begin{proposition}[Measure convergence]\label{prop:measure}
  The logarithmic Calabi--Yau measures converge weakly to $\nu$:
  \begin{equation}\label{eq:concentration}
    \lambda_\tau\rightharpoonup\nu
    \qquad\text{as }\tau\to0.
  \end{equation}
\end{proposition}

\begin{proof}
  The flat projective model $\mathcal X$ is normal~\cite[\S7.2]{hjmm}.
  Adjunction trivialises its relative dualising bundle with the residue
  form. With the constant Hermitian metric in this trivialisation,
  Boucksom--Jonsson~\cite[Theorem~8.1]{bj} applies to this normal model:
  its proof pulls the bundle and metric back to a log resolution and
  applies the snc convergence theorem~\cite[Theorem~3.4]{bj} there. The resolution can be chosen
  isomorphic near the regular coordinate points $\zeta_i$. Thus the
  minimal dlt model in~\cite[\S7.2]{hjmm} identifies the skeleton, while
  Boucksom--Jonsson give the limit on their hybrid space: a sum over the
  facets of their integral affine measures, weighted by residues; see also~\cite{Kollar:2013}.
  If $W$
  is the union of
  fixed small neighbourhoods of the $\zeta_i$, the concentration statement
  of~\cite[Lemma~9.1]{hjmm} is
  \begin{equation}
    \eta_\tau(X_\tau\setminus W)\to0.
  \end{equation}
  It remains to compare the hybrid space with the map $y_\tau$ on $W$ and
  to show that the residual weights are equal.

  Near $\zeta_i$ we work in the chart $z_i=1$ and fix some $\ell\ne i$.
  Since $P$ is a unit there, the functions
  \begin{equation}
    w_\ell=z_\ell/P(z),\qquad w_j=z_j\quad(j\ne i,\ell),
  \end{equation}
  are local coordinates with $\prod_{j\ne i}w_j=\tau$.
  Shrinking the neighbourhood makes $\abs{w_j}<1$, so their normalised
  logarithms lie in $F_i$. They differ from $y_\tau$ by $O(t^{-1})$,
  because $\sum_{j\ne i}\log\abs{z_j}=-t+\log\abs P$ in this chart and
  $\log\abs P$ is bounded.
  Up to sign, the residue coefficient relative to the standard logarithmic
  residue is $(1-z_\ell\partial_\ell P/P)^{-1}$, whose value at $\zeta_i$ is one.
  Thus every maximal face has the same residual weight, independently of
  $P(\zeta_i)$. By Boucksom--Jonsson the faces therefore carry their
  integral affine measure, which normalises to~$\nu$. For a bounded
  continuous function $g$ on $V$, we can extend $g|_B$ to a bounded continuous
  function $\tilde g$ on the hybrid space of the resolution~\cite[\S2]{bj}
  with $\abs{\tilde g}\le\norm g_\infty$, so Boucksom--Jonsson give
  $\int\tilde g\,d\eta_\tau\to\int_Bg\,d\nu$. On $W$ the hybrid topology is
  given by the normalised logarithms of the $w_j$, which lie within
  $O(t^{-1})$ of $y_\tau$, so $\tilde g-g\circ y_\tau\to0$ uniformly on $W$
  by compactness of the facets. Off $W$ both functions are bounded by
  $\norm g_\infty$, so the complement contributes at most
  $2\norm g_\infty\eta_\tau(X_\tau\setminus W)$.
  Both errors tend to zero along arbitrary complex sequences $\tau\to0$.
\end{proof}

For the Fermat polynomial $P=\sum_i z_i^n$, the convergence also follows
from~\cite[Proposition~3.14]{li}.

Section~\ref{sec:closing} uses weak convergence only through the following
estimate: a quantity suppressed like $e^{-tq}$ can survive in the limit only
where $q$ vanishes.

\begin{lemma}[Concentration]\label{lem:concentration}
  Let $q\ge0$ be continuous on $V$, and let $q_t$ satisfy
  $\norm{q_t-q}_\infty\to0$ along a parameter sequence with
  $\tau\to0$. If measurable functions $a_t$ on $X_\tau$ satisfy
  \begin{equation}
    0\le a_t(z)\le\min\braces*{1,e^{-tq_t(y(z))}},
  \end{equation}
  then
  \begin{equation}
    \limsup_t\int_{X_\tau}a_t\,d\eta_\tau\le\nu\{q=0\}.
  \end{equation}
\end{lemma}

\begin{proof}
  We want to split $X_\tau$ based on whether $q(y)$ is small, because
  $a_t$ is exponentially small elsewhere. For this reason we fix
  $\delta>0$ and introduce the closed set
  $V_\delta=\{y\in V:q(y)\le\delta\}$, which does not depend on $t$.
  With $\delta_t=\norm{q_t-q}_\infty\to0$, bounding $a_t$ by $1$ where
  $y\in V_\delta$ and by $e^{-t(\delta-\delta_t)}$ elsewhere gives
  \begin{equation}
    \int_{X_\tau}a_t\,d\eta_\tau
    \le\lambda_\tau(V_\delta)+e^{-t(\delta-\delta_t)} .
  \end{equation}
  The second term tends to zero. Since $V_\delta$ is closed,
  Proposition~\ref{prop:measure} and the portmanteau theorem give
  $\limsup\lambda_\tau(V_\delta)\le\nu(V_\delta)$. The sets $V_\delta$
  decrease to $\{q=0\}$ as $\delta\downarrow0$.
\end{proof}

\section{Balanced metrics at fixed degree}\label{sec:closing}

Throughout this section the degree $k$ is fixed and $\tau\ne0$ is small
enough for Lemma~\ref{lem:basis} to apply, so that we can pose the
balanced equation~\eqref{eq:balanced} in the monomial basis
$s=(z^{k\alpha})_{\alpha\in\mathcal A_k}$. This is balancing against a
fixed measure in the sense of~\citet[\S2.2]{donaldson09}, and we first
check that a solution exists. The image of $X_\tau$ under the
complete linear system lies in no proper projective subspace, and the
logarithm of the norm of every nonzero section is integrable against the
smooth measure $\eta_\tau$. Hence~\cite[Proposition~3]{donaldson09} gives a
solution, unique up to multiplication by a positive scalar, for every
$k\ge1$.

Rescaling $H$ rescales $G=H^{-1}$ inversely and
preserves~\eqref{eq:balanced}. In this section we fix the scale by
$\min_\alpha G_{\alpha\alpha}=1$, and we return to the normalisation
$\max_\alpha H_{\alpha\alpha}=1$ of Theorem~\ref{thm:main} at the end. The
two normalisations differ in general; the proof of
Theorem~\ref{thm:unconditional} shows that they agree up to a factor
tending to one. In the
proofs, a subscript $t$ marks quantities along a sequence of parameters with
$\tau\to0$.

\subsection{Diagonal transport and soft cells}

Before we treat the full matrices $G$ and $H$, we restrict them to their diagonal component, which immediately relates Donaldson's balanced metrics to optimal transport. The balanced equation~\eqref{eq:balanced} is the
critical-point equation of
\begin{equation}\label{eq:J}
  \mathcal J(H)=N\int_{X_\tau}\log(s^\dagger Hs)\,d\eta_\tau-\log\det H,
\end{equation}
with $s^\dagger Hs$ evaluated in the representatives~\eqref{eq:logcoords}.
Now suppose $H$ is diagonal, write $H=\diag(e^{-ktv_\alpha})$, and substitute to obtain
\begin{equation}\label{eq:Jidentity}
  -\frac{\mathcal J(H)}{Nkt}
  =-\frac1{kt}\int_V\log\sum_\gamma e^{-kt(2\gamma\cdot y+v_\gamma)}\,d\lambda_\tau(y)
  -\frac1N\sum_\gamma v_\gamma.
\end{equation}
Up to an additive constant independent of $v$, the right side is the
semi-discrete entropic Kantorovich dual functional
of~\citet[Eq.~(4.72)]{merigot_chapter_2021}. Its source is
$\lambda_\tau$, its target puts mass $1/N$ on each site of
$\mathcal A_k$, its cost is $2\alpha\cdot y$, and its temperature is
$1/(kt)$.

This transport can be most easily stated via \emph{soft cells} on the affine hyperplane $V$, which we define by
\begin{equation}\label{eq:softmax}
  u^v_\alpha(y)
  =\frac{e^{-kt(2\alpha\cdot y+v_\alpha)}}
  {\sum_\gamma e^{-kt(2\gamma\cdot y+v_\gamma)}}.
\end{equation}
For a measure $\mu$ on $V$, write $\mu(\varphi)=\int_V\varphi\,d\mu$,
componentwise for vector functions, so that
$\mu(u^v)=(\mu(u_\alpha^v))_\alpha$ is the vector of soft-cell masses.
At a maximiser $v$ of~\eqref{eq:Jidentity}, every soft cell
$u_\alpha^v$ has $\lambda_\tau$-mass $1/N$, and $v$ is the Kantorovich
potential at temperature $1/(kt)$. As $t\to\infty$, $\lambda_\tau$
approaches $\nu$ and the soft cells approach indicator functions of hard
cells on $B$ away from their overlaps. Up to a constant independent
of~$v$,~\eqref{eq:Jidentity} then approaches~\eqref{eq:dual},
whose maximisers are the equal-volume weights $f$
(Theorem~\ref{thm:equalvol}).

For a diagonal balanced matrix $H=\diag(e^{-ktv_\alpha})$, the weights
$v$ would be such a maximiser: since
$\abs{z^{k\alpha}}^2H_{\alpha\alpha}=e^{-kt(2\alpha\cdot y+v_\alpha)}$,
the $\alpha$-th diagonal entry of~\eqref{eq:balanced} says that
$\lambda_\tau(u_\alpha^v)=1/N$. The balanced matrix is not diagonal,
however. The proof keeps the soft cells~\eqref{eq:softmax} and takes
their weights from the diagonal of the Gram matrix $G$;
Section~\ref{sec:rigidity} shows that these weights converge to $f$.

\subsection{The Gram diagonal}

Substituting $G=H^{-1}$ into the balanced equation~\eqref{eq:balanced} we obtain
\begin{equation}\label{eq:gram}
  G_{\alpha\beta}
  =N\int_{X_\tau}\frac{z^{k\alpha}\overline{z^{k\beta}}}{s^\dagger Hs}\,d\eta_\tau .
\end{equation}
For finite $t$, define the \emph{Gram weights}, inverse Gram diagonal,
and ratio
\begin{equation}\label{eq:gram-exponents}
  \theta_\alpha=\frac1{kt}\log G_{\alpha\alpha},
  \qquad
  D=\diag(1 / G_{\alpha\alpha}),
  \qquad
  R(z)=\frac{s^\dagger Ds}{s^\dagger Hs},
\end{equation}
and write $u_\alpha=u_\alpha^\theta$. The entries of $D$ are $e^{-kt\theta_\alpha}$, so $D$ gives precisely the soft shares with weights $\theta$. It is formed from diagonal entries of $G$ and need not be equal to the diagonal of $H$. Our normalisation gives
$\min_\alpha\theta_\alpha=0$. Since the numerator of $R$ is the denominator
of the soft cells $u_\alpha$, equation~\eqref{eq:gram} gives
\begin{equation}\label{eq:Rexact}
  \int_{X_\tau}u_\alpha(y(z))R(z)\,d\eta_\tau(z)=
  \int_{X_\tau}\frac{\abs{z^{k\alpha}}^2G_{\alpha\alpha}^{-1}}{s^\dagger Hs}\,d\eta_\tau=
  \frac1N.
\end{equation}
Equation~\eqref{eq:Rexact} is an equal-share equation for the actual balanced matrix. The change from its full quadratic form to the diagonal form of $D$ is absorbed into the source $R\eta_\tau$.
Since $\sum_\alpha u_\alpha=1$, by summing~\eqref{eq:Rexact} over $\alpha$ we get $\int_{X_\tau}R\,d\eta_\tau=1$. Thus the pushforwards $(y_\tau)_*(R\,\eta_\tau)$ are probability
measures on $V$ for every $\tau$, and the Gram weights are exactly the potentials of the
entropic problem~\eqref{eq:Jidentity} with this source in place of $\lambda_\tau$
and temperature $1/(kt)$. We must identify the limiting weights without first assuming that this change of source is small.

To identify the weights $\theta$ and control this change of source, we introduce the correlation matrix
\begin{equation}\label{eq:factorisation}
  \mathcal C=D^{1/2}GD^{1/2},
\end{equation}
and observe that $\mathcal C\succ0$, $\mathcal C_{\alpha\alpha}=1$, and
$H=D^{1/2}\mathcal C^{-1}D^{1/2}$. The latter also relates the diagonal
entries with
\begin{equation}\label{eq:thetadiff}
  H_{\alpha\alpha}G_{\alpha\alpha}=(\mathcal C^{-1})_{\alpha\alpha}.
\end{equation}

The following bounds show that each soft-cell mass is exponentially small
away from its hard cell and that correlations are controlled by the
overlap of two soft cells. They require no prior estimate on
$\mathcal C-I$.

\begin{lemma}[Soft-cell and correlation bounds]\label{lem:apriori}
  We have $R\le N$ and, for every site $\alpha$,
  \begin{equation}\label{eq:softcellbounds}
    0\le u_\alpha R\le e^{-kth_\alpha^\theta}\le1.
  \end{equation}
  For every pair of sites $\alpha$, $\beta$,
  \begin{equation}\label{eq:corrbound}
    \abs{\mathcal C_{\alpha\beta}}
    \le N\int_{X_\tau}R\sqrt{u_\alpha u_\beta}\,d\eta_\tau.
  \end{equation}
\end{lemma}

\begin{proof}
  Cauchy--Schwarz gives $\abs{s_\gamma}^2
    \le G_{\gamma\gamma}\,s^\dagger G^{-1}s$ and hence
  \begin{equation}
    u_\gamma R
    =\frac{\abs{s_\gamma}^2}{G_{\gamma\gamma}s^\dagger G^{-1}s}\le1
  \end{equation}
  for every $\gamma$. Thus $R\le1/\max_\gamma u_\gamma\le N$ and
  $u_\alpha R\le u_\alpha/\max_\gamma u_\gamma=e^{-kth_\alpha^\theta}$.
  Taking absolute values in~\eqref{eq:gram} gives~\eqref{eq:corrbound}.
  Its integrand is controlled by the geometric mean of the single-site
  bounds:
  \begin{equation}\label{eq:overlapbound}
    R\sqrt{u_\alpha u_\beta}
    =\sqrt{(u_\alpha R)(u_\beta R)}
    \le e^{-\frac{kt}2(h_\alpha^\theta+h_\beta^\theta)}\le1.
  \end{equation}
\end{proof}

\subsection{Identification and orthogonality}\label{sec:rigidity}

We first obtain compactness of the Gram weights, then
identify every subsequential limit and show that distinct sections become
orthogonal.

\begin{lemma}[Bounded spread]\label{lem:bounded}
  The Gram weights are bounded:
  \begin{equation}\label{eq:spread}
    \limsup_{\tau\to0}\max_\alpha\theta_\alpha\le2.
  \end{equation}
\end{lemma}

\begin{proof}
  We argue by contradiction. Fix $\delta>0$ and suppose that
  $\max_\alpha\theta_\alpha\ge2+\delta$ along a sequence with $\tau\to0$.
  Passing to a subsequence, we can fix sites $\alpha$, $\beta$ with
  $\theta_\alpha\ge2+\delta$ and $\theta_\beta=0$.
  Since $L^\theta\le c_\beta^\theta$, on all of $V$
  \begin{equation}
    h_\alpha^\theta\ge c_\alpha^\theta-c_\beta^\theta\ge g,
    \qquad g(y)=2(\alpha-\beta)\cdot y+2+\delta.
  \end{equation}
  On $B$ we have $2(\alpha-\beta)\cdot y\ge-2$, hence $g\ge\delta$.
  Off $B$ the affine function $g$ can be negative, so put
  $g^+=\max\{g,0\}$. By~\eqref{eq:softcellbounds},
  $u_\alpha R\le\min\braces{1,e^{-ktg^+}}$ on $V$, so
  Lemma~\ref{lem:concentration} with $q_t=q=kg^+$ gives
  \begin{equation}
    \frac1N=\limsup_t\int_{X_\tau}u_\alpha R\,d\eta_\tau
    \le\nu\{g\le0\}=0.
  \end{equation}
  This contradiction proves~\eqref{eq:spread}.
\end{proof}

\begin{theorem}[Subsequential rigidity]\label{thm:rigidity}
  Suppose that $\theta\to v$ along a parameter sequence with $\tau\to0$.
  Then $v=f$, the equal-volume weights with $\min f=0$, and
  $\mathcal C\to I$ along that sequence.
\end{theorem}

\begin{proof}
  Since $\theta\to v$, the margins~\eqref{eq:cell} satisfy
  $\norm{h_\alpha^\theta-h_\alpha^v}_\infty\le2\delta_t\to0$, where
  $\delta_t=\norm{\theta-v}_\infty$.
  Applying Lemma~\ref{lem:concentration} to~\eqref{eq:softcellbounds}, with
  $q=kh_\alpha^v$ and $q_t=kh_\alpha^\theta$, gives
  \begin{equation}
    \frac1N=\limsup_t\int_{X_\tau}u_\alpha R\,d\eta_\tau
    \le \nu\braces*{h_\alpha^v=0}.
  \end{equation}
  Since $\nu$ is supported on $B$ and
  $\{h_\alpha^v=0\}\cap B=\Lag_\alpha^v$, every cell has
  $\nu(\Lag_\alpha^v)\ge1/N$.
  By Proposition~\ref{prop:comparison} the difference $v-f$ is constant, and
  both vectors have minimum zero, so $v=f$. Its cells meet in null sets by
  Theorem~\ref{thm:equalvol}.

  For the correlations, take
  $q_t=\tfrac k2(h_\alpha^\theta+h_\beta^\theta)$ and
  $q=\tfrac k2(h_\alpha^v+h_\beta^v)$. The margin estimates again give
  $\norm{q_t-q}_\infty\le2k\delta_t\to0$, and their nonnegativity gives
  $\{q=0\}\cap B=\Lag_\alpha^v\cap\Lag_\beta^v$.
  For $\alpha\ne\beta$, applying Lemma~\ref{lem:concentration} to the
  overlap bound~\eqref{eq:overlapbound} with these functions and using
  the correlation bound~\eqref{eq:corrbound} gives
  \begin{equation}
    \limsup\abs{\mathcal C_{\alpha\beta}}
    \le N\nu(\Lag_\alpha^v\cap\Lag_\beta^v)=0 .
  \end{equation}
  Since $N$ is fixed and the diagonal entries are one,
  $\mathcal C\to I$ in operator norm.
\end{proof}

It remains to transfer these conclusions from $G$ to $H$. The following
linear-algebra estimates quantify both the diagonal error and the change
of source through $R$.

\begin{lemma}[Defect bounds]\label{lem:defectbounds}
  Put $\epsilon=\norm{\mathcal C-I}_{\mathrm{op}}$ and assume $\epsilon<1$.
  Then
  \begin{equation}\label{eq:diagonalerror}
    0\le H_{\alpha\alpha}G_{\alpha\alpha}-1
    \le\frac{\epsilon^2}{1-\epsilon},
    \qquad 1-\epsilon\le R\le1+\epsilon.
  \end{equation}
\end{lemma}

\begin{proof}
  With $E=\mathcal C-I$ we have $\diag E=0$, so the expansion
  \begin{equation}
    \mathcal C^{-1}=I-E+E^2\mathcal C^{-1}
  \end{equation}
  and~\eqref{eq:thetadiff} give the first bound. Since $E$ and
  $\mathcal C^{-1}$ commute, $E^2\mathcal C^{-1}$ is positive semidefinite,
  with operator norm at most $\epsilon^2/(1-\epsilon)$.

  With $\tilde s=D^{1/2}s$, the quotient
  $R=\tilde s^\dagger\tilde s/(\tilde s^\dagger\mathcal C^{-1}\tilde s)$
  lies between the extreme eigenvalues of $\mathcal C$, which lie in
  $[1-\epsilon,1+\epsilon]$.
\end{proof}

\begin{theorem}[Fixed-degree limit]\label{thm:unconditional}
  Let $P$ be admissible, fix $k\ge1$, and let $f$ be the equal-volume weights
  of Theorem~\ref{thm:equalvol} with $\min f=0$. Let $H$ be the balanced
  matrix, normalised by $\max_\alpha H_{\alpha\alpha}=1$, and put $G=H^{-1}$.
  As $\tau\to0$,
  \begin{equation}\label{eq:target}
    -\frac1{kt}\log H_{\alpha\alpha}\to f_\alpha,
    \qquad
    \frac1{kt}\log G_{\alpha\alpha}\to f_\alpha
    \qquad(\alpha\in\mathcal A_k),
  \end{equation}
  and the correlation matrix
  $\mathcal C=\bigl(G_{\alpha\beta}/\sqrt{G_{\alpha\alpha}G_{\beta\beta}}\bigr)$
  tends to $I$ in operator norm. The normalised exponents $f_\alpha$ depend only on
  $n$ and $k$, not on the admissible polynomial $P$.
\end{theorem}

\begin{proof}
  We first work in the normalisation $\min_\alpha G_{\alpha\alpha}=1$ of this
  section. By Lemma~\ref{lem:bounded} the Gram weights are bounded, and by
  Theorem~\ref{thm:rigidity} every subsequential limit of $\theta$ is $f$,
  with $\mathcal C\to I$ along it. Hence $\theta\to f$ and $\mathcal C\to I$
  along the whole family. Lemma~\ref{lem:defectbounds} gives
  $H_{\alpha\alpha}G_{\alpha\alpha}=(\mathcal C^{-1})_{\alpha\alpha}\to1$, so
  \begin{equation}
    -\frac1{kt}\log H_{\alpha\alpha}
    =\theta_\alpha-\frac1{kt}\log(\mathcal C^{-1})_{\alpha\alpha}\to f_\alpha.
  \end{equation}

  It remains to pass to the normalisation $\max_\alpha H_{\alpha\alpha}=1$
  of the theorem. Put $\epsilon=\norm{\mathcal C-I}_{\mathrm{op}}\to0$. We
  have $\max_\alpha D_{\alpha\alpha}=1$, and by the same lemma,
  via~\eqref{eq:diagonalerror}, each $H_{\alpha\alpha}$ lies between
  $D_{\alpha\alpha}$ and $(1+\epsilon^2/(1-\epsilon))D_{\alpha\alpha}$. Consequently
  $1\le\max_\alpha H_{\alpha\alpha}\le1+\epsilon^2/(1-\epsilon)\to1$.
  Rescaling $H$ to $\max_\alpha H_{\alpha\alpha}=1$ therefore multiplies $H$
  and $G$ by factors tending to one, which changes none of the limits.
  Rescaling does not change $\mathcal C$.
\end{proof}

\begin{remark}[What the proof uses]\label{rem:inputs}
  Only weak convergence $\lambda_\tau\rightharpoonup\nu$ is needed. The
  Calabi--Yau measure enters through
  Proposition~\ref{prop:measure}, so the same conclusions hold for balancing
  against any probability measures on $X_\tau$ whose logarithmic images
  converge weakly to $\nu$, provided balanced solutions exist. The normalised section
  costs are exactly $2\alpha\cdot y$ by~\eqref{eq:monomialcost}, and the
  rest of the argument uses the equal-volume cells, their uniqueness,
  and their null overlaps from Section~\ref{sec:equalvol}.
\end{remark}

\begin{remark}[Conditioning]\label{rem:conditioning}
  By the Rayleigh quotient at the basis vectors, the largest eigenvalue
  of $H$ is at least $\max_\alpha H_{\alpha\alpha}$, and the smallest is at
  most $\min_\alpha H_{\alpha\alpha}$. Conversely, with
  $\epsilon=\norm{\mathcal C-I}_{\mathrm{op}}$ as in
  Lemma~\ref{lem:defectbounds}, the eigenvalues of $\mathcal C$ lie in
  $[1-\epsilon,1+\epsilon]$, so~\eqref{eq:factorisation} gives
  $D/(1+\epsilon)\le H\le D/(1-\epsilon)$. By the min--max principle the
  same bounds hold for the eigenvalues in decreasing order, so the $j$th
  largest eigenvalue of $H$ is $\abs\tau^{kf_{(j)}+o(1)}$, where
  $f_{(1)}\le\dots\le f_{(N)}$ are the weights in increasing order. Since $\min f=0$,
  Theorem~\ref{thm:unconditional} therefore gives, for the condition number
  of $H$, which is also that of $G=H^{-1}$,
  \begin{equation}
    \operatorname{cond}(H)=\abs\tau^{-k\max_\alpha f_\alpha+o(1)}\qquad(\tau\to0).
  \end{equation}
  For $k\ge2$ the pure powers have positive weight by
  Proposition~\ref{prop:balancing}, so at fixed degree the balanced matrix
  becomes ill-conditioned at a rate set by the largest equal-volume weight;
  for the torus, $k\max_\alpha f_\alpha=\floor{k^2/4}/k$ by~\eqref{eq:floorlaw}.
\end{remark}

Theorem~\ref{thm:unconditional} also describes the balanced Fubini--Study
potential.

\begin{corollary}[Balanced potentials]\label{cor:potentials}
  Normalise $H$ by $\max_\alpha H_{\alpha\alpha}=1$, and evaluate
  $s^\dagger Hs$ in the representatives~\eqref{eq:logcoords}. Then
  \begin{equation}\label{eq:potentials}
    \sup\,\abs*{\frac1{kt}\log(s^\dagger Hs)+L^f\circ y}\to0
    \qquad\text{as }\tau\to0,
  \end{equation}
  the supremum being over the complement of the coordinate divisors in
  $X_\tau$.
\end{corollary}

\begin{proof}
  We form $\theta$, $D$, and $R$ by~\eqref{eq:gram-exponents} in this
  normalisation. Since $s^\dagger Hs=(s^\dagger Ds)/R$, we can combine the bounds
  $1-\epsilon\le R\le1+\epsilon$ of Lemma~\ref{lem:defectbounds}, where
  $\epsilon=\norm{\mathcal C-I}_{\mathrm{op}}\to0$, with the largest-term
  estimate for the sum
  $s^\dagger Ds=\sum_\gamma e^{-kt(2\gamma\cdot y+\theta_\gamma)}$ to get
  \begin{equation}
    \abs*{\frac1{kt}\log(s^\dagger Hs)+L^f(y)}
    \le\norm{\theta-f}_\infty+\frac{\log N-\log(1-\epsilon)}{kt}.
  \end{equation}
  The right side tends to zero by Theorem~\ref{thm:unconditional}.
\end{proof}

\section{The continuum limit}\label{sec:limit}

We now let $k\to\infty$ in the weights $f=f^{(k)}$ of
Theorem~\ref{thm:unconditional}. They converge to the solution of a
continuum transport problem on $A$ in the same normalised monomial
coordinates (Theorem~\ref{thm:continuum}). Together with
Corollary~\ref{cor:potentials}, this gives the iterated limit of the
balanced potentials (Corollary~\ref{cor:iterated}). In
Section~\ref{sec:tropMA} we translate the limit to the conventions
of~\cite{hjmm} and identify it with the conjugate of their tropical
Monge--Amp\`ere potential, the potential of the semi-flat metric.

\subsection{The continuum problem in monomial coordinates}

The site boundary $A$ and its grids $\mathcal A_k$ were introduced in
Section~\ref{sec:equalvol}. We equip $A$ with the probability measure $\mu$
proportional to integral affine measure on each facet of $A$, with the
same constant on every facet. By Lemma~\ref{lem:equid}(ii), $\mu$ is the
weak limit of the uniform measures on the sites,
\begin{equation}
  \mu_k=\frac1N\sum_{\alpha\in\mathcal A_k}\delta_\alpha.
\end{equation}
For a continuous weight $v$ on $A$, we can use the same envelope construction,
now with the minimum over $A$, and define its transport dual by
\begin{equation}\label{eq:continuumdual}
  L^v(y)=\min_{x\in A}(2x\cdot y+v(x)),\qquad
  \mathcal E_\infty(v)=\nu(L^v)-\mu(v).
\end{equation}
The finite envelope $L^{f^{(k)}}$ continues to mean the minimum over
$\mathcal A_k$ on all of $V$. Its canonical conjugate extension to $A$ is
\begin{equation}\label{eq:conjugateextension}
  \widehat f^{(k)}(x)=\max_{y\in B}(L^{f^{(k)}}(y)-2x\cdot y).
\end{equation}
We call a continuous weight \emph{canonical} if
\[
  v(x)=\max_{y\in B}(L^v(y)-2x\cdot y).
\]
A canonical weight is determined by its envelope on $B$, and the same
formula extends it to a convex $2$-Lipschitz function on the affine
span of $A$. Applying the conjugate formula to any continuous weight
does not raise its values and preserves its envelope on $B$, so it
does not decrease the dual. It therefore suffices to maximise over
canonical weights.
Optimality can be tested on couplings: if a coupling $\pi$ of $\nu$ and $\mu$
lies on the contact set $\{L^v(y)=2x\cdot y+v(x)\}$ of a weight $v$, then
for every continuous weight $v'$,
\begin{equation}\label{eq:certificate}
  \mathcal E_\infty(v')=\int(L^{v'}(y)-v'(x))\,d\pi
  \le\int2x\cdot y\,d\pi=\mathcal E_\infty(v),
\end{equation}
with equality exactly when $\pi$ also lies on the contact set of $v'$.
The cell map $S_k(y)=\alpha$ on $\Lag_\alpha^{f^{(k)}}$ is defined
outside the null overlaps. Since the cells have equal volumes,
$(S_k)_*\nu=\mu_k$.

\begin{lemma}[Conjugacy and lattice approximation]\label{lem:equid}~
  \begin{enumerate}
    \item[(i)] The extension $\widehat f^{(k)}$ satisfies
          \begin{equation}\label{eq:siterecovery}
            \widehat f^{(k)}(\alpha)=f^{(k)}_\alpha\quad(\alpha\in\mathcal A_k),\qquad
            L^{f^{(k)}}=L^{\widehat f^{(k)}}\quad\text{on }B,
          \end{equation}
          it is $2$-Lipschitz, and $\min_A\widehat f^{(k)}=0$.
    \item[(ii)] Every point of a facet of $A$ is a convex combination of
          sites on that facet within distance $\sqrt n/k$, and
          $\mu_k\rightharpoonup\mu$.
  \end{enumerate}
\end{lemma}

\begin{proof}
  For (i), $L^{f^{(k)}}\le c^{f^{(k)}}_\alpha$ gives
  $\widehat f^{(k)}(\alpha)\le f^{(k)}_\alpha$, with equality at the
  points of the nonempty cell of $\alpha$. Taking $x=\alpha$ in the
  envelope of $\widehat f^{(k)}$ then gives
  $L^{\widehat f^{(k)}}\le L^{f^{(k)}}$, and the
  definition~\eqref{eq:conjugateextension} gives the reverse inequality
  on $B$. The function $\widehat f^{(k)}$ is a maximum of affine
  functions with slopes $-2y$, $y\in B$, of norm at most two.
  A minimum-weight site has a zero coordinate. By symmetry every
  coordinate hyperplane contains such a site, so $L^{f^{(k)}}(e_i)=0$ for
  every $i$.
  For $x\in A$ we can choose $i$ with $x_i=0$, so the conjugate formula gives
  $\widehat f^{(k)}(x)\ge0$, with equality at a minimum-weight site.

  For (ii), we round $kx$ by subtracting its coordinatewise floors. The
  fractional entries have integer sum, so if any are fractional, at least
  two are. We can then shift an amount from one to the other, in either
  direction, until one reaches zero or one. The original vector is a convex
  combination of these two endpoints. Repeating this leaves only zero-one
  vectors. Adding back the floors and dividing by $k$ proves the claim;
  the zero coordinate of the facet stays fixed. Finally, Riemann sums on
  each facet give $\mu_k\rightharpoonup\mu$, since the sites on more than
  one facet are a vanishing fraction of all $N$ sites.
\end{proof}

\subsection{The degree limit}

We compare the envelopes on the whole hyperplane $V$, since the logarithmic image of a smooth fibre does not need to lie on $B$ only. This will let us pass from the discrete weights to the continuum limit in the balanced potentials.

\begin{theorem}[Continuum limit]\label{thm:continuum}
  For each fixed $n\ge3$, the continuum dual $\mathcal E_\infty$ has a
  unique canonical maximiser $f^\infty$ with $\min_Af^\infty=0$, and it is
  symmetric. In the gauges $\min_{\mathcal A_k}f^{(k)}=\min_Af^\infty=0$,
  as $k\to\infty$,
  \begin{equation}\label{eq:continuumrate}
    \norm{\widehat f^{(k)}-f^\infty}_{C^0(A)}
    +\sup_{y\in V}\abs{L^{f^{(k)}}(y)-L^{f^\infty}(y)}\to0.
  \end{equation}
  In particular, $\max_\alpha\abs{f^{(k)}_\alpha-f^\infty(\alpha)}\to0$.
\end{theorem}

\begin{proof}
  By Lemma~\ref{lem:equid}(i), the extensions $\widehat f^{(k)}$ are
  $2$-Lipschitz with minimum zero, and by~\eqref{eq:siterecovery} the
  couplings $\pi_k=(\mathrm{id},S_k)_*\nu$ of $\nu$ and $\mu_k$ lie on the
  contact sets of the extensions. By the Arzel\`a--Ascoli and Prokhorov
  theorems, along a subsequence $\widehat f^{(k)}\to v$ uniformly and
  $\pi_k\rightharpoonup\pi$, a coupling of $\nu$ and $\mu$. The nonpositive functions
  $L^{\widehat f^{(k)}}(y)-2x\cdot y-\widehat f^{(k)}(x)$ vanish
  $\pi_k$-almost everywhere and converge uniformly, so their limit vanishes
  on the support of $\pi$. Thus $\pi$ lies on the contact set of $v$, and
  $v$ maximises $\mathcal E_\infty$ by~\eqref{eq:certificate}. Uniform
  limits keep $v$ canonical, symmetric, and of minimum zero.

  Let $v'$ be another canonical maximiser. By equality
  in~\eqref{eq:certificate}, $\pi$ lies on its contact set as well, so for
  $\mu$-almost every $x$ there is $y\in B$ such that $-2y$ is a subgradient
  of both convex functions $v,v'$ at $x$. Their tangential gradients agree almost
  everywhere on each facet of $A$. Hence $v'-v$ is constant on the
  connected set $A$, and zero by normalisation. By uniqueness, the whole
  sequence converges uniformly to $f^\infty=v$.

  For the envelopes, we can write each $x\in A$ as a convex combination of
  sites within distance $\sqrt n/k$ by Lemma~\ref{lem:equid}(ii). Averaging
  the sampled costs then cancels $2\alpha\cdot y-2x\cdot y$ exactly, and the
  Lipschitz bound for $f^\infty$ gives, on all of $V$,
  \begin{equation}\label{eq:samplingerror}
    0\le\min_{\alpha\in \mathcal A_k}(2\alpha\cdot y+f^\infty(\alpha))-L^{f^\infty}(y)\le2\sqrt n/k.
  \end{equation}
  Consequently
  $\sup_V\abs{L^{f^{(k)}}-L^{f^\infty}}
    \le\max_\alpha\abs{f^{(k)}_\alpha-f^\infty(\alpha)}+2\sqrt n/k$.
\end{proof}

Being convex, $f^\infty$ attains its maximum at the vertices. By Jensen's
inequality on each facet, it attains its minimum at the barycentre, where
it vanishes by symmetry and normalisation.

\begin{example}[The torus]\label{ex:torus}
  When $n=3$, the floor law~\eqref{eq:floorlaw} gives, on an edge
  $x_\ell=0$ with other indices $i,j$,
  $f^\infty(x)=\tfrac14(x_i-x_j)^2$ and
  $\abs{f^{(k)}_\alpha-f^\infty(\alpha)}\le1/(4k^2)$ for the sites $\alpha$ on that edge.
\end{example}

\begin{corollary}[Iterated limit]\label{cor:iterated}
  For each $k$, let $H_k$ be the balanced matrix normalised by
  $\max_\alpha(H_k)_{\alpha\alpha}=1$, and evaluate $s^\dagger H_ks$
  in the representatives~\eqref{eq:logcoords}. Then
  \begin{equation}
    \lim_{k\to\infty}\limsup_{\tau\to0}\,
    \sup\,\abs*{\frac1{kt}\log(s^\dagger H_ks)+L^{f^\infty}\circ y}=0,
  \end{equation}
  the supremum being over the complement of the coordinate
  divisors in $X_\tau$.
\end{corollary}

\begin{proof}
  At fixed $k$, Corollary~\ref{cor:potentials} gives the inner limit
  with $L^{f^{(k)}}$ in place of $L^{f^\infty}$. Since $y$ takes
  values in $V$, replacing $L^{f^{(k)}}$ by $L^{f^\infty}$ costs at
  most $\sup_V\abs{L^{f^{(k)}}-L^{f^\infty}}$, which tends to zero by
  Theorem~\ref{thm:continuum}.
\end{proof}

\subsection{Identification with the semi-flat potential}\label{sec:tropMA}

So far we have described the continuum weight only through the monomial
cost $2x\cdot y$. We finish by identifying its geometric meaning. To compare
with the tropical Monge--Amp\`ere
solution of~\cite{hjmm}, we first recall the lattice conventions
of~\cite[\S\S1.1--1.3]{hjmm},
\begin{equation}
  M=\{a\in\ZZ^n:\textstyle\sum_i a_i=0\},\qquad
  N_{\mathrm{lat}}=\ZZ^n/\ZZ\mathbf1,\qquad
  \Delta=\conv\{ne_i-\mathbf1\}.
\end{equation}
The polar
$\{\mathfrak n:\langle m,\mathfrak n\rangle\le1\text{ for all }m\in\Delta\}$
has vertices $-\bar e_i$; this is the sign convention of~\cite{hjmm},
opposite to that of~\cite{li}. The dictionary
\begin{equation}\label{eq:dict}
  x\mapsto m=nx-\mathbf1,\qquad y\mapsto\mathfrak n=-\bar y
\end{equation}
identifies the site and skeleton boundaries $A,B$ with the boundaries of
these polar simplices, with pairing
\begin{equation}\label{eq:pairing}
  \langle m,\mathfrak n\rangle=1-nx\cdot y,\qquad
  2x\cdot y=\frac2n(1-\langle m,\mathfrak n\rangle).
\end{equation}
The factor $n$ converts the normalised monomial simplex to the
anticanonical simplex used in~\cite{hjmm}. We identify functions and measures
through these maps. By~\cite[Lemma~4.5, Theorem~5.2]{hjmm}, there is a
symmetric $c$-convex potential $\Psi$, unique modulo constants. Its
conjugate and the conjugacy identity read
\begin{equation}
  \Psi^c(m)=\sup_{\mathfrak n\in B}
  (\langle m,\mathfrak n\rangle-\Psi(\mathfrak n)),
  \qquad
  \Psi(\mathfrak n)=\sup_{m\in A}
  (\langle m,\mathfrak n\rangle-\Psi^c(m)),
\end{equation}
and its transport map satisfies
\begin{equation}
  T_\Psi(m)=\argmax_{\mathfrak n\in B}
  (\langle m,\mathfrak n\rangle-\Psi(\mathfrak n)),\qquad
  (T_\Psi)_*\mu=\nu.
\end{equation}
The map is defined almost everywhere. Integral-affine measure on
$\partial\Delta$ has total mass $n^{n-1}/(n-2)!$; after division by this
mass, its pullback is $\mu$. This is the tropical Monge--Amp\`ere equation
of~\cite{hjmm}, with right-hand side $\frac{n^{n-1}}{(n-2)!}\nu$ before
probability normalisation. Since $\Psi$ is unique modulo constants, we can
normalise it so that $\min_A\Psi^c=0$. By conjugacy and~\eqref{eq:pairing},
$\tfrac2n\Psi^c$ is a canonical weight for our cost, with envelope
$\tfrac2n(1-\Psi)$ on $B$. The coupling
$(T_\Psi,\mathrm{id})_*\mu$ has marginals $\nu,\mu$ and lies on its
contact set, so by~\eqref{eq:certificate} this weight is a symmetric
maximiser of $\mathcal E_\infty$. Uniqueness in
Theorem~\ref{thm:continuum} identifies
\begin{equation}\label{eq:continuumpair}
  f^\infty=\frac2n\Psi^c,\qquad
  L^{f^\infty}=\frac2n(1-\Psi)\quad\text{on }B.
\end{equation}
Thus the limit in Corollary~\ref{cor:iterated} is the potential
$-L^{f^\infty}=\tfrac2n(\Psi-1)$ on the skeleton. Off the singular set
of~\cite[Lemma~16]{ah}, its local representatives
$\tfrac2n(\Psi-\langle m,\cdot\rangle)$ in the affine trivialisations
of~\cite[\S3.4]{hjmm} are smooth~\cite[Theorem~3]{ah}, and their Hessians
determine the semi-flat base metric, up to scale, with flat torus
fibres~\cite[\S4.5]{li_metric}.
Since the transport problem is unchanged when $A$ and $B$ are exchanged,
$\tfrac n2\widehat f^{(k)}$ also solves the equation of~\cite{hjmm} with the
atomic measure $\mu_k$ in place of $\nu$. By the continuity of its solution in
the measure~\cite[Theorem~5.2]{hjmm}, this gives a second proof that
$\widehat f^{(k)}\to f^\infty$. Our proof also bounds the envelopes on all of
$V$, as Corollary~\ref{cor:iterated} requires.
The statements above concern potentials.
The cell maps also recover the underlying transport, as follows.

\begin{corollary}[Convergence of the partitions]\label{cor:plans}
  For $\nu$-almost every $y\in B$, the function
  $x\mapsto2x\cdot y+f^\infty(x)$ has a unique minimiser $S(y)$.
  Then $S_k\to S$ almost everywhere and in $L^p(\nu)$ for $1\le p<\infty$,
  and
  \begin{equation}
    (\mathrm{id},S_k)_*\nu\rightharpoonup(\mathrm{id},S)_*\nu
    =(T_\Psi,\mathrm{id})_*\mu.
  \end{equation}
  This is the unique optimal coupling of $\nu,\mu$ for cost $2x\cdot y$,
  and $S,T_\Psi$ are inverse almost everywhere.
\end{corollary}

\begin{proof}
  Contact is a graph in either direction almost everywhere
  by~\cite[Lemma~4.5]{hjmm}. Outside these null sets and the countable union
  of finite-degree ties, uniform convergence implies that every limit
  point of $S_k(y)$ is $S(y)$. Since $A$ is bounded, dominated convergence gives
  $L^p$ convergence and the weak convergence of the induced couplings.
  Every optimal coupling must be supported on
  the same contact graph. Hence the optimal coupling is unique and
  $S,T_\Psi$ are inverse almost everywhere.
\end{proof}

\section{Further questions}\label{sec:outlook}

We have given a tropical interpretation of the balanced equation at the large complex structure limit. In this regime the balanced potential is dominated by the diagonal entries of $H$, whose exponents can be computed from the equal-volume problem without computing balanced metrics. Furthermore, the $k\to\infty$ limit of these diagonal contributions recovers the semi-flat metric potential of the degeneration.

The first open question is whether a similar description exists for
the off-diagonal entries and for subleading corrections to the
diagonal. Such a description would be a step towards computing
Ricci-flat potentials away from the large complex structure limit.
Unlike the diagonal exponents, the off-diagonal entries depend on $P$:
the balanced matrix is invariant under the isometries of $X_\tau$,
which for the Fermat family makes $H$ diagonal when
$k<n-1$~\cite[\S3.1 and Appendix~A]{berglund_balanced_2026}. The off-diagonal
entries observed in~\cite[\S4.1]{berglund_balanced_2026} obey their
own power laws.

The second question is whether the equal-volume construction gives
convergence of the metrics themselves. This paper treats only the
potentials, and metric convergence does not follow from them directly.
Our two limits are also iterated: convergence along paths with $k$ and $t$
growing together is open.

A third direction is to pose the equal-volume problem for other
maximal degenerations. Remark~\ref{rem:inputs} lists what the proof of
Theorem~\ref{thm:main} uses: weak convergence of the logarithmic
measures, a basis whose normalised logarithmic sizes are explicit
costs on the skeleton, and null overlaps of the cells. The site space
then need not look like the skeleton. For complete intersections
$\prod_{i\in I_l}z_i=\tau P_l$ ($l=1,\dots,r$), with the coordinates
split into blocks $I_l$, the special fibre has dual complex
$\partial(\Delta^{I_1}\times\cdots\times\Delta^{I_r})$, while the monomials
divisible by no $\prod_{i\in I_l}z_i$ have normalised exponents on the
boundary of the polar polytope, the free sum of the simplices. For the
K3 surface $\{z_1z_2=\tau P_2,\ z_3z_4z_5=\tau P_3\}\subset\PP^4$, the
skeleton is the boundary of a triangular prism and the sites fill the
boundary of a triangular bipyramid. The hypersurfaces of this paper
are the case $r=1$, where the simplex is self-dual.

For maximal degenerations in general, Boucksom--Jonsson~\cite{bj} supply the limiting
skeletal measure. Blum--Liu construct valuatively independent section
bases at sufficiently divisible degrees over the formal
disc~\cite[Theorem~1.3]{blum_valuative_2026}. In the semistable
maximal setting, distinct local slopes~\cite[Lemma~3.2]{li_valuative_2026}
make weighted ties null for skeletal Lebesgue measure. An extension
also requires realising these bases by meromorphic complex sections
with logarithmic size estimates. Power laws of the same kind were
observed numerically for complete intersections such as a
threefold in $\PP^5$~\cite[\S4.5]{berglund_balanced_2026}.

There is another observation that we can make numerically based on the computed equal-volume weights. Namely, they appear to be sensitive to a singular locus $\Sigma_A$ in $A$, where the weights live. To define it, call the set of $y\in B$ at which $x\in A$ attains the minimum in~\eqref{eq:continuumdual} for $v=f^\infty$, that is, where $L^{f^\infty}(y)=2x\cdot y+f^\infty(x)$, the \emph{limiting cell} of $x$. It is the continuum analogue of the cells $\Lag_\alpha^f$, and by Corollary~\ref{cor:plans} it is the single point $T_\Psi(x)$ for $\mu$-almost every $x$. The facets of $A$ divide $A$ into pieces, and the limiting cells divide it again, into the sets of points whose limiting cells lie in a given facet of $B$. The locus $\Sigma_A$ is where the boundaries of the two divisions meet. It consists of the points of $A$ that lie in at least two facets of $A$ and whose limiting cells are not contained in the relative interior of any facet of $B$. This is the counterpart on $A$ of the singular set that Andreasson and Hultgren attach to the transport problem on $B$~\cite[Definition~4]{ah}.

\begin{conjecture}[Sharp continuum rates]
  In the gauges of Theorem~\ref{thm:continuum}, the equal-volume weights $f^{(k)}_\alpha$ converge to $f^\infty(\alpha)$ at the rate $O(k^{-2})$ uniformly on compact subsets of $A\setminus\Sigma_A$, and at the rate $O(k^{-2}\log k)$ uniformly on $A$.
\end{conjecture}

In this paper $A=B$, $\mu=\nu$, and the cost $2x\cdot y$ is symmetric in $x$ and $y$, so the transport problem is unchanged when $A$ and $B$ are exchanged. Hence $\Sigma_A$ coincides with the singular locus $\Sigma$ of the semi-flat metric on $B$, the set of points with at least two vanishing coordinates whose largest coordinate is attained at least twice~\cite[Lemma~16]{ah}.

For the quartic K3, $\Sigma_A$ consists of the six edge midpoints. We
compared the solutions at degrees $k$, $2k$, and $4k$ for $k$ up to $450$,
measuring the weights from a vertex. At the facet barycentres and other
regular points, the differences between degrees $k$ and $2k$ decay like
$k^{-2}$. At the edge midpoints they decay more slowly, consistent with a
term $-0.157\,k^{-2}\log k$ in the weights.
All these degrees are divisible by $3$, so the facet barycentres are sites,
with weight zero in the gauge $\min f^{(k)}=0$ of the conjecture by
Proposition~\ref{prop:balancing}. Passing to that gauge subtracts the
barycentre difference, which is $O(k^{-2})$, from every difference, so the
same rates hold there. The six edge midpoints also form $\Sigma$, where
$\Psi$ is not $C^{1,1}$ and the semi-flat metric is asymptotic to the
Gross--Wilson metric~\cite{jmps}. For regularity of transport between more
general symmetric measures on simplex boundaries, see~\cite{ahjmm}.

\subsection*{Acknowledgments}
PB thanks the CERN Theoretical Physics Department for support over the years.
TH is grateful to the Mathematics Department of the University of Maryland and to the Physics Department of the University of Novi Sad, Serbia, for recurring hospitality and resources.
VJ thanks the NSF Institute for Artificial Intelligence and Fundamental Interactions (IAIFI) and the Department of Physics at Northeastern University for hospitality during his sabbatical when part of this research was undertaken.
VJ is supported by the South African Research Chairs Initiative of the Department of Science, Technology, and Innovation and the National Research Foundation (grant 78554).
VM is supported by a studentship from Trinity College, University of Cambridge.
CM  acknowledges  support from the Melete Foundation through the \textit{Conjecture Laboratory} (grant AW00683).

\subsection*{Statements and declarations}
\emph{Competing interests.} The authors have no competing interests to
declare.

\emph{Data availability.} The balanced metric data discussed in
Appendix~\ref{sec:validation} are available in~\cite{berglund_balanced_2026-1}.
The GitHub repository at \url{https://github.com/mirjanic/posture} computes the equal-volume weights.

\emph{AI disclosure.} LLMs were used while preparing the manuscript and implementing the equal-volume computations. The authors assume all
responsibility for the claims presented here.

\appendix

\section{Examples and numerics}\label{sec:examples}

The equal-volume problem can be solved without computing a balanced metric on
any smooth fibre. In this appendix we derive the closed form for torus weights~\eqref{eq:floorlaw},
record the first quartic K3 values, document the numerical methods behind
Figures~\ref{fig:lattice} and~\ref{fig:potentials}, and compare the exponents
with the balanced-metric data that motivated the theorem.

\subsection{The torus}\label{app:floorlaw}

For $n=3$ the skeleton is the boundary of a triangle whose edges have
integral affine length one, so $B$ has total length $3$ and $\nu$ is that length
divided by $3$. Here $N=3k$, so each cell has target $\nu$-volume $1/(3k)$,
or total length $1/k$.

\begin{proposition}[Floor law]\label{prop:floorproof}
  For an allowed site $\alpha$, delete one zero entry and call the remaining
  entries $a,b$, with $a+b=1$; for a pure power either choice gives the same
  value below. The unique equal-volume weights with minimum zero are
  \begin{equation}
    f_\alpha=-ab+\frac1{k^2}\floor*{\frac{k^2}{4}}
    =\frac1{k^2}\floor*{\frac{k^2(a-b)^2}{4}}.
  \end{equation}
  Every cell has total length $1/k$.
\end{proposition}

\begin{proof}
  We can identify $A$ and $B$ with $\RR/3\ZZ$ by oriented integral-affine
  arclength, placing $e_1,e_2,e_3$ at $0,1,2$. Each site $\alpha$ then has an
  antipode $\alpha^*$, the point at arclength $3/2$ from $\alpha$. These antipodes form the
  uniform grid $3/2+k^{-1}\ZZ\pmod3$, whose Voronoi arcs have the desired
  length $1/k$. We construct weights that give exactly these arcs.

  Up to a constant, these weights are $\widetilde f_\alpha=-ab$. By symmetry
  it suffices to examine $F_1$. The antipode of $e_1$ is its midpoint, so we
  measure distance $x$ along this edge from the midpoint, $y=(0,1/2-x,1/2+x)$.
  In the edge interior, the facet rule restricts winners to
  $\alpha_1=\max\alpha$. Such sites are $(1-r,r,0)$ or $(1-r,0,r)$,
  with $0\le r\le1/2$; their arclengths are $r$ and $3-r$, so their
  antipodes have midpoint coordinates $r$ and $-r$, respectively.
  Thus $q=\alpha_3-\alpha_2$ places $\alpha^*$ at $-q$, and
  \[
    2\alpha\cdot y=|q|+2qx,\qquad
    \widetilde f_\alpha=-|q|(1-|q|)=q^2-|q|.
  \]
  Consequently
  \begin{equation}\label{eq:edgecost}
    2\alpha\cdot y+\widetilde f_\alpha=(x+q)^2-x^2.
  \end{equation}
  The term $-x^2$ is independent of the site, so the winner has the nearest
  antipode on this edge. Reflection at each vertex preserves the grid.
  A nearest grid point is at distance at most $1/(2k)$; if it lies outside
  the edge, reflection across the intervening vertex gives a point on the
  edge at least as close. Hence the edgewise rules give the circle's
  Voronoi arcs, up to endpoints, and every cell has length $1/k$.

  Finally, $\min\widetilde f=-\floor{k^2/4}/k^2$. Normalising and using
  uniqueness gives the first formula; the second follows from
  \begin{equation}\label{eq:reducedfloor}
    \floor*{\frac{k^2(a-b)^2}{4}}
    =\floor*{\frac{k^2}{4}}-k^2ab,
  \end{equation}
  since $(a-b)^2=1-4ab$ and $k^2ab\in\ZZ$.
\end{proof}

The product $ab$ ranges from zero at a pure power to $\floor*{k^2/4}/k^2$ when $a$
and $b$ are as close as possible, so by~\eqref{eq:reducedfloor} the spread of
the torus weights is $\max f-\min f=\floor*{k^2/4}/k^2$: this is $1/4$ for even
$k$ and $1/4-1/(4k^2)$ for odd $k$. The most suppressed diagonal entry on the
torus therefore decays like $\abs{\tau}^{\floor{k^2/4}/k}$.

For $n=3$ the fibres are elliptic curves, and translations by their
$3k$-torsion points preserve $\eta_\tau$. Lifted to $\mathcal O(k)$, they act
on $H^0(X_\tau,\mathcal O(k))$, of dimension $3k=N$, through an irreducible
Heisenberg representation, so by uniqueness and Schur's lemma $G$ is
proportional to the $L^2$ Gram matrix of the flat metric for every $k$ and
$\tau$, as for the theta-function embeddings of~\cite{wang_zhang_2016}. The
floor law can therefore also be checked with theta functions.

\subsection{Exact values}

In general, the cell volumes are piecewise polynomial functions of the
weights, so at small degrees we can recover the weights exactly.

By~\eqref{eq:Sninv}, the unknown weights are indexed by the $S_n$-orbits
of sites, modulo a common constant. Every allowed site has a zero entry,
so the remaining entries of $k\alpha$ form a partition of $k$ into at most $n-1$ parts.
Thus $\abs{\mathcal A_k/S_n}$ is the number of such partitions.

\begin{samepage}
  \begin{proposition}[Algebraicity]\label{prop:degree}
    For every $n\ge3$ and $k\ge1$, the equal-volume weights with $\min f=0$
    are algebraic over $\QQ$.
  \end{proposition}
\end{samepage}

\begin{proof}
  Each facet piece of a cell has fixed rational normals and offsets affine
  in the weights, and $\nu$ has rational density in integral affine
  coordinates. So each cell volume is a polynomial with rational
  coefficients on each of finitely many sets of weights cut out by rational
  affine equations and inequalities. Hence the weights $v$ with $\min v=0$
  that solve~\eqref{eq:equalvol} form a semialgebraic set defined
  over~$\QQ$, and by Theorem~\ref{thm:equalvol} this set contains only $f$.
  By the Tarski--Seidenberg principle~\cite{bcr}, a nonempty semialgebraic
  set defined over $\QQ$ has a point with real algebraic coordinates, so $f$
  is algebraic.
\end{proof}

For $k=2$ there are two orbits, and Example~\ref{ex:leveltwo} gives the
solution~\eqref{eq:levelk2gen}; for the quartic K3,
$f_{e_i}=1/3-\sqrt{10}/15=0.1225148227\ldots$. Weights with the same $k$
need not have the same algebraic degree. At $(n,k)=(4,3)$, the mixed weight
is exactly $\sqrt{2/15}/3$, of degree $2$; the pure-power weight
$(10-2\sqrt5+\sqrt{30})/45=0.2445575471\ldots$ has degree $4$.
At $k=2$, by Capelli's
theorem~\cite[Chapter~VI, Theorem~9.1]{lang}, the weight $f_{e_i}$
in~\eqref{eq:levelk2gen} has degree $d=n-2$ unless $n$ is odd and $(n+1)/2$ is a perfect
$p$-th power for some prime $p\mid n-2$. The smallest such $n$ is $n=53$, where
$54/2=3^3$ and the degree falls from $51$ to $17$. Next several $n$ are $431$, $1457$, and $2047$. Since the number of unknowns $\abs{\mathcal A_k/S_n}\sim k^{n-2}/((n-1)!(n-2)!)$ grows quickly with $k$,
exact algebraic solutions are impractical beyond small $k$, and we solve the problem numerically.

\subsection{Numerical methods and reproducibility}\label{app:numerics}

Our implementation solves the volume equations given by the gradient of the
concave functional~\eqref{eq:dual}, using $S_n$ symmetry to index weights by
orbits. At small degrees, L-BFGS-B~\cite{byrd_lbfgsb_1995} initialisation is followed by damped Newton
refinement using the Hessian of the dual functional~\eqref{eq:dual}~\cite{kmt}. This initialisation is
needed because at equal weights many cells are empty, so their Hessian rows
vanish.

Large degrees use a further geometric reduction to one ordered chamber
of one facet, with one site per orbit and target volumes obtained
from~\eqref{eq:facetmass} and the stabilisers of the sites. In dimensions $d=2$ (K3) and $d=3$ (quintic), all chamber cells
are constructed together from a regular triangulation, obtained as the
lower convex hull of lifted sites using Qhull~\cite{barber_quickhull_1996}. Dual segments are clipped to
the chamber by Liang--Barsky clipping~\cite{liang_barsky_1984}; polygon and divergence-theorem formulas
then give face measures, cell volumes, and first moments. These data provide
the objective, its gradient, and its sparse Hessian without
numerical quadrature. The triangulation is reused while its local convexity
tests still hold.

Continuation supplies initial weights by moving least
squares~\cite{lancaster_salkauskas_1981} from the normalised weights at
solved degrees. Newton steps are damped by a multiple of the Hessian
diagonal, as in the Levenberg--Marquardt method, and accepted when the
dual functional does not decrease. The linear systems are weighted graph
Laplacians. For the K3 they are solved by sparse LU, whose factorisation
then preconditions conjugate gradients in later steps; for the quintic,
by Jacobi-preconditioned conjugate gradients. The largest saved runs,
the K3 at degree $3072$ ($787\,969$ orbits, $18\,874\,370$ sites) and the
quintic at degree $600$ ($1\,537\,801$ orbits, $180\,002\,500$ sites),
needed three and four Newton steps after initialisation and reached
relative volume residuals $6.50\times10^{-10}$ and $8.33\times10^{-11}$ in
double precision, where roundoff sets the stopping floor.

The implementation indexes monomials by integer vectors $k\alpha$ and
returns the power-law exponents $kf_\alpha$. Dividing its indices and
weights by $k$ gives the convention used here, with identical cells and
volume residuals.

The reported stopping residual is
\begin{equation}\label{eq:solverresidual}
  r=N\max_\alpha\abs*{\nu(\Lag_\alpha^f)-\frac1N}.
\end{equation}
It measures the error in the computed cell volumes; it does not bound the
error in the weights.

\subsection{Relation to the motivating balanced-metric data}\label{sec:validation}

The fitted power laws of~\cite{berglund_balanced_2026} motivated the
equal-volume problem. Their data are available
in~\cite{berglund_balanced_2026-1}. The calculation uses $10^6$ sampled points,
with importance weights converting the sampling measure to the Calabi--Yau
measure, and fits $\log\abs{H_{\alpha\alpha}}$ against $t=\log\abs{n\psi}$ at
$34$ parameters $\psi\in[10,100]$ in that paper's notation; in our notation
$\tau=(n\psi)^{-1}$. See that paper's Appendix~A.

There is a basis distinction when $k\ge n$. The recorded matrix is an
ambient pseudoinverse indexed by all degree-$k$ monomials, whereas
Theorem~\ref{thm:main} uses the allowed-monomial basis. On $X_\tau$ the
forbidden monomials reduce to allowed ones. Multiplication by
$\prod_i z_i$ identifies the degree-$(k-n)$ monomials with the forbidden
normalised indices $\kappa$. In this indexing, multiplication by $P$ has an
allowed coefficient block $P_{\mathrm a}$ and a forbidden block $P_{\mathrm f}$. The forbidden block of multiplication by
$\prod_i z_i-\tau P$ is $I-\tau P_{\mathrm f}$, which is invertible near
$\tau=0$. Eliminating that block gives the exact reduction
\begin{equation}\label{eq:neumann}
  z^{k\kappa}
  =\sum_{\gamma\in\mathcal A_k}
  \bracks*{\tau P_{\mathrm a}
    \parens*{I-\tau P_{\mathrm f}}^{-1}}_{\gamma\kappa}
  z^{k\gamma} .
\end{equation}
Thus the forbidden sections are $s_{\rm forbidden}=Qs$ with
$Q=O(\abs{\tau})=O(e^{-t})$ at fixed $k$. Order the full section vector
as $s_{\rm full}=Ts$, with $T=\binom{I}{Q}$. For the ambient representative
associated with an intrinsic form $H$,
\begin{equation}\label{eq:ambientcomparison}
  H^{\rm amb}=(T^+)^\dagger H T^+,
  \qquad H=T^\dagger H^{\rm amb}T,
\end{equation}
where $T^+=(T^\dagger T)^{-1}T^\dagger$. Its allowed principal block is
$MHM$, where $M=(I+Q^\dagger Q)^{-1}=I+O(e^{-2t})$. Since
$H^{\rm amb}_{\alpha\alpha}=\norm{H^{1/2}Me_\alpha}^2$ and
$H_{\alpha\alpha}=\norm{H^{1/2}e_\alpha}^2$, the triangle inequality gives
\begin{equation}\label{eq:ambientdiagonal}
  \abs*{(H^{\rm amb}_{\alpha\alpha})^{1/2}-H_{\alpha\alpha}^{1/2}}
  \le\norm{H^{1/2}(M-I)e_\alpha}
  \le\sum_{\gamma\in\mathcal A_k}\abs{(M-I)_{\gamma\alpha}}H_{\gamma\gamma}^{1/2}.
\end{equation}
With $\max_\gamma H_{\gamma\gamma}=1$ the right side is $O(e^{-2t})$, so
Theorem~\ref{thm:main} gives the ambient allowed diagonal the same exponent
$kf_\alpha$ whenever $kf_\alpha<4$. The largest entry of $H^{\rm amb}$ is a
diagonal entry by positivity, and by~\eqref{eq:ambientdiagonal} and
$Q=O(e^{-t})$ it is $1+o(1)$. Normalising $H^{\rm amb}$ by its largest
entry, as in~\cite{berglund_balanced_2026}, therefore changes no exponent.

For the cubic the restriction $kf_\alpha<4$ can be removed. With
$a=\max_i\alpha_i$, the floor law~\eqref{eq:floorlaw} reads
$kf_\alpha=\floor{k^2/4}/k-ka(1-a)$, and $1/2\le a\le1$. If $\gamma$ is
another site, with largest entry $a'$, then
\begin{equation}
  k\abs{f_\alpha-f_\gamma}=k\abs{a-a'}(a+a'-1)
  \le\parens*{1-\frac1k}k\abs{a-a'},
\end{equation}
because $a+a'\le2-1/k$ whenever $a'\ne a$. Each use of
$\prod_iz_i=\tau P$ in~\eqref{eq:neumann} contributes a factor $\tau$ and
replaces an exponent vector $u$ by $u-\mathbf1+w$, where $z^w$ is a monomial
of $P$, so it changes the largest entry by at most two. In
$M-I=\sum_{j\ge1}(-Q^\dagger Q)^j$, a term of order $\abs\tau^r$ in
$(M-I)_{\gamma\alpha}$ therefore joins $\gamma$ to $\alpha$ by $r$ such
steps or their reverses, and $k\abs{a-a'}\le2r$. If $r$ is the lowest
order present, Theorem~\ref{thm:main} gives
\begin{equation}
  \abs{(M-I)_{\gamma\alpha}}H_{\gamma\gamma}^{1/2}
  \le\abs\tau^{r-k\abs{f_\alpha-f_\gamma}/2+o(1)}H_{\alpha\alpha}^{1/2}
  \le\abs\tau^{r/k+o(1)}H_{\alpha\alpha}^{1/2}.
\end{equation}
Hence the right side of~\eqref{eq:ambientdiagonal} is
$o(H_{\alpha\alpha}^{1/2})$, and
$H^{\rm amb}_{\alpha\alpha}/H_{\alpha\alpha}\to1$ at every degree. The
exponent formula conjectured in~\cite[\S4.2]{berglund_balanced_2026}
therefore holds for the ambient matrix as well.

Table~\ref{tab:fitcomparison} compares the recorded ambient diagonal fits
with these exponents. We select every recorded diagonal orbit fit with
allowed indices and positive theoretical exponent, for $2\le k\le18$ on the
torus, where the restriction $kf_\alpha<4$ is not needed, and $2\le k\le12$ on
the K3, where all exponents are below $4$. Each
orbit counts once, without multiplicity weighting or cuts based on fit
quality or discrepancy. Here $f^{\rm fit}_\alpha$ is minus the fitted slope
divided by $k$, and the relative discrepancy is
$\abs{f^{\rm fit}_\alpha-f_\alpha}/f_\alpha$.

\begin{table}[ht]
  \centering
  \begin{tabular}{lcrrr}
    \toprule
    Family     & $k$       & Fits & Median    & Maximum   \\
    \midrule
    Torus      & $2$--$18$ & $81$ & $0.197\%$ & $0.677\%$ \\
    Quartic K3 & $2$--$12$ & $89$ & $0.971\%$ & $9.41\%$  \\
    \bottomrule
  \end{tabular}
  \caption{Relative discrepancies of the recorded ambient diagonal fits
    from the equal-volume exponents.}
  \label{tab:fitcomparison}
\end{table}

The largest discrepancy is the pure square $z_i^2$ on the K3 at $k=2$,
fitted at $0.268$ against $2f_{e_i}=0.245$. It decreases as the fitting
window moves out: the same data give $0.261$ on $\psi\in[20,200]$ and
$0.250$ on $\psi\in[100,1000]$. On the K3 the largest discrepancy at each
degree is below $3\%$ for $k\ge6$ and below $2\%$ for $k\ge8$.

\bibliographystyle{plainnat}
\bibliography{refs}

\end{document}